\documentclass[11pt]{amsart}
\usepackage[T1]{fontenc}
\usepackage[utf8]{inputenc}
\usepackage{lmodern}
\usepackage{tikz,wrapfig,needspace}
\usetikzlibrary{arrows.meta}
\usepackage{float}
\usepackage{amsmath,amssymb,amsthm,mathtools}
\usepackage[a4paper,margin=28mm]{geometry}
\usepackage{microtype,booktabs,array}
\usepackage{xcolor}
\usepackage[colorlinks=true,linkcolor=blue!45!black,citecolor=blue!45!black,urlcolor=blue!45!black]{hyperref}
\usepackage{enumitem}
\setlist[enumerate]{leftmargin=*,itemsep=3pt}
\usepackage{parskip}

\newtheorem{mainthm}{Theorem}
\newtheorem{proposition}{Proposition}[section]

\newtheorem{lemma}[proposition]{Lemma}
\newtheorem{corollary}[proposition]{Corollary}
\newtheorem{definition}[proposition]{Definition}
\theoremstyle{remark}
\newtheorem{remark}[proposition]{Remark}
\newtheorem{example}[proposition]{Example}
\numberwithin{equation}{section}
\newcommand{\C}{\mathbb C}
\newcommand{\R}{\mathbb R}
\newcommand{\Q}{\mathbb Q}
\newcommand{\Z}{\mathbb Z}
\newcommand{\PP}{\mathbb P}
\newcommand{\eps}{\varepsilon}
\newcommand{\Nef}{\operatorname{Nef}}

\newcommand{\NE}{\overline{\operatorname{NE}}}
\newcommand{\Eff}{\overline{\operatorname{Eff}}}
\newcommand{\Bl}{\operatorname{Bl}}
\newcommand{\vol}{\operatorname{vol}}
\newcommand{\mult}{\operatorname{mult}}
\newcommand{\interior}{\operatorname{int}}
\newcommand{\M}{\mathcal M}
\newcommand{\m}{\mathfrak m}
\title[Maximal Seshadri constants and non-polyhedral nef cones]
      {Maximal multipoint Seshadri constants and non-polyhedral nef cones}

\author{Antonio Laface}
\address{Departamento de Matem\'atica, Universidad de Concepci\'on,
Casilla 160-C, Concepci\'on, Chile}
\email{alaface@udec.cl}

\author{Luca Ugaglia}
\address{Dipartimento di Matematica e Informatica, Universit\`a degli Studi
di Palermo, Via Archirafi 34, 90123 Palermo, Italy}
\email{luca.ugaglia@unipa.it}

\thanks{The authors were partially supported by Proyecto FONDECYT Regular
No.~1230287. The second author is member of INdAM -- GNSAGA}


\date{}
\begin{document}

\begin{abstract}
We give a self-contained account of the recent proof, due to OpenAI, that
multipoint Seshadri constants of an ample line bundle at very general
points are maximal once the number of points is large enough. Our aim is
to make the ideas of the proof as transparent as possible. Along the way
we obtain a uniform argument for all dimensions $n\ge2$, with an explicit
bound on the number of points that improves the original one in higher
dimension. We then apply this result to show that the blow-up of a smooth
complex projective variety of dimension $n\ge2$ at sufficiently many very
general points has a nef cone that is not polyhedral. In dimension
three we obtain sharp thresholds: the nef cone of the blow-up of $\PP^3$
at $r$ very general points is polyhedral if and only if $r\le8$, and that
of $(\PP^1)^3$ if and only if $r\le6$. We also deduce non-polyhedrality of
cones of codimension-two cycles in higher dimension.
\end{abstract}
\maketitle

\section*{Introduction}

Let $Y$ be a smooth complex projective variety of dimension $n\ge2$, and
let $\pi\colon X=\Bl_{p_1,\ldots,p_r}Y\to Y$ be its blow-up at $r$ points,
with exceptional divisors $E_1,\ldots,E_r$. This paper has two aims. The
first is to explain the recent proof, due to OpenAI, that multipoint
Seshadri constants at very general points are eventually maximal
\cite{OAI26b,OAI26c}. A large part of the paper,
Section~\ref{sec:preliminaries}, is devoted to a self-contained account of
this result, illustrated by pictures and worked examples and written so as
to bring out its underlying ideas. The second aim is to apply maximality
to the geometry of the nef cone $\Nef(X)$: we show that $\Nef(X)$ is not
polyhedral when the points are very general and sufficiently many, and we
determine the sharp thresholds for $\PP^3$ and $(\PP^1)^3$.

\subsection*{Maximal multipoint Seshadri constants}

Let $L$ be an ample line bundle on $Y$. The \emph{multipoint Seshadri
constant} $\eps(L;p_1,\ldots,p_r)$ is the largest real number $\eps$ such
that $\pi^*L-\eps\sum_iE_i$ is nef. Since a nef class has nonnegative top
self-intersection and $(\pi^*L-\eps\sum_iE_i)^n=L^n-r\eps^n$, one always
has
\[
 \eps(L;p_1,\ldots,p_r)\le\Bigl(\frac{L^n}{r}\Bigr)^{1/n},
\]
and the Seshadri constant is called \emph{maximal} when equality holds. In
its asymptotic form, the Nagata--Biran--Szemberg conjecture predicts that
the Seshadri constant at $r$ very general points is maximal once $r$ is
sufficiently large. For $Y=\PP^2$ and $L=\mathcal O_{\PP^2}(1)$ this is
Nagata's conjecture, which predicts maximality for every $r\ge10$. Both
conjectures have recently been proved by OpenAI: Nagata's conjecture in
\cite{OAI26a}, the case of arbitrary polarized surfaces in \cite{OAI26b},
and the case of dimension at least three in \cite{OAI26c}.

Section~\ref{sec:preliminaries} contains a complete proof of eventual
maximality. We follow the exponent-set and jet-interpolation strategy of
\cite{OAI26c}, but reorganize the argument so as to make its ideas as
transparent as possible. By simplifying the integral-coordinate step of
\cite[Proposition~4.1]{OAI26c}, we obtain a single argument for all
$n\ge2$, together with the following explicit threshold.

\begin{mainthm}\label{thm:maximality}
Let $Y$ be a smooth projective variety of dimension $n\ge2$, $L$ an ample
line bundle on $Y$, and $q\ge1$ an integer such that $qL$ is very ample.
Let $C=2q$, unless $q=L^n=1$, in which case $C=3$. Then for every integer
$r>C^nL^n$ and very general $p_1,\ldots,p_r\in Y$,
\[
 \eps(L;p_1,\ldots,p_r)=\Bigl(\frac{L^n}{r}\Bigr)^{1/n}.
\]
\end{mainthm}

For comparison, the threshold used in \cite[Section~6.1]{OAI26c} is
$r>(100q)^nL^n$. In dimension two, Theorem~\ref{thm:maximality} is also
covered by the work of Bruce discussed below, except for
$(\PP^2,\mathcal O_{\PP^2}(1))$, where $C=3$ and the statement amounts to
Nagata's conjecture.

The proof of Nagata's conjecture has quickly led to further work.
Expositions of it are given by Tevelev \cite{Tev26}, who also extends the
interpolation argument to determine the nef and pseudoeffective cones of
certain weighted blow-ups of the projective plane, and by Eckl
\cite{Eck26}, who presents the proof in a self-contained way and examines
its formalization in Lean. Bruce \cite{Bru26} develops a tropical approach
to the surface case of the Nagata--Biran--Szemberg conjecture, replacing
the theta-function arguments with tropical estimates on the supports of
Laurent polynomials. In particular, if $qL$ is very ample, her results
yield maximality for $r\ge4q^2L^2$, except for the projective plane with
its standard polarization, as well as stronger bounds under suitable
nodality assumptions on the linear system. These works concern the plane
or, more generally, surfaces, whereas our account covers the
higher-dimensional results of \cite{OAI26c}. It shares with \cite{Bru26}
the reduction to interpolation on a torus, but proceeds directly, by
transforming exponent sets associated with flag valuations.

A related line of work concerns maximality for small numbers of points
and, in particular, the occurrence of irrational Seshadri constants.
Building on the valuative results of \cite{Tev26}, Rollenske
\cite{Rol26} transfers maximality from monomial valuations on polarized
surfaces to Seshadri constants on cyclic covers, obtaining new examples
of irrational Seshadri constants on K3 surfaces and on surfaces of
general type. Cao \cite{Cao26} develops this approach further using
finite morphisms and collisions of fat points, and proves that the
hyperplane bundle on a very general smooth surface of degree $d\ge4$ in
$\PP^3$ has maximal Seshadri constant at any number of very general
points. These results give stronger bounds for specific families of
surfaces, whereas Theorem~\ref{thm:maximality} applies to arbitrary
smooth polarized varieties.

\subsection*{Non-polyhedral nef cones}

The second aim of this paper is to understand when the nef cone
$\Nef(X)\subset N^1(X)_\R$ is \emph{polyhedral}, that is, generated by
finitely many rays, which need not be rational. We show that
polyhedrality always fails for sufficiently many very general points.

\begin{mainthm}\label{thm:main}
Let $Y$ be a smooth complex projective variety of dimension $n\ge2$. There
is an integer $r_0=r_0(Y)$ such that, for every $r\ge r_0$, the blow-up of
$Y$ at $r$ very general points has non-polyhedral nef cone. One may take
$r_0=2^n\delta+1$ if $Y$ admits a projective embedding of degree
$\delta\ge2$, and $r_0=3^n+1$ if $Y=\PP^n$.
\end{mainthm}

By duality, the cone of curves $\NE(X)$ is not polyhedral either. For
$Y=\PP^n$, this answers \cite[Question~5.10]{CLO16}; combined with the
conification argument of \cite[Lemma~5.6]{CLO16}, it also answers the
existence part of \cite[Question~5.9]{CLO16} for cycles of every
dimension $1\le k\le n-1$.

Theorem~\ref{thm:main} is proved in Section~\ref{sec:main}, by combining
Theorem~\ref{thm:maximality} with a criterion for non-polyhedrality
(Proposition~\ref{prop:criterion}), and its bounds are illustrated on
concrete examples in \S\ref{sec:examples}.

\subsection*{Sharp thresholds and codimension-two cycles}

In dimension three, the irrational Seshadri constants of \cite{LU26}
yield sharp thresholds for blow-ups of $\PP^3$ and $(\PP^1)^3$. Denote by
$X_r^n$ and $Y_r^n$ the blow-ups of $\PP^n$ and $(\PP^1)^n$, respectively,
at $r$ very general points. Recall that a ray $\rho$ of a closed convex
cone $\sigma$ is \emph{exposed} if it is the intersection of $\sigma$ with
the kernel of a linear form that is nonnegative on $\sigma$; for $\sigma=\NE(X)$,
this means that $\rho=\NE(X)\cap B^\perp$ for some nef real divisor class
$B$. Every exposed ray is extremal, and every extremal ray of a polyhedral
cone is exposed. Hence a cone with a non-exposed extremal ray is not
polyhedral.

\begin{mainthm}\label{thm:sharp-threefolds}
\leavevmode
\begin{enumerate}[label=\textup{(\roman*)}]
 \item The cones $\NE(X_r^3)$ and $\Nef(X_r^3)$ are polyhedral if and only if
 $r\le8$.
 \item The cones $\NE(Y_r^3)$ and $\Nef(Y_r^3)$ are polyhedral if and only if
 $r\le6$.
\end{enumerate}
Moreover, $\NE(X_9^3)$ and $\NE(Y_7^3)$ each contain an extremal ray that
is not exposed.
\end{mainthm}

The polyhedral ranges were already known: Coskun, Lesieutre, and Ottem
proved that the cone of curves of $X_r^n$ is generated by linear classes
precisely when $r\le2^n$ \cite[Proposition~4.1]{CLO16}, and Bini and
Ugaglia proved that the cone of curves of $Y_r^n$ is fibre-generated
precisely when $r\le n!$ \cite[Theorem~3.7]{BU26}. Beyond these ranges,
however, the failure of generation does not by itself imply
non-polyhedrality, and Theorem~\ref{thm:sharp-threefolds} completes both
classifications in dimension three. It is proved in
Propositions~\ref{prop:nine-points} and~\ref{prop:seven-product-points}.

Finally, the threefold results propagate to cones of codimension-two
cycles in all higher dimensions.

\begin{mainthm}\label{thm:codimension-two}
Let $n\ge3$. The following cones of pseudoeffective cycles of dimension
$n-2$ are not polyhedral:
\begin{enumerate}[label=\textup{(\roman*)}]
 \item $\Eff_{n-2}(X_r^n)$ for every $r\ge n+6$;
 \item $\Eff_{n-2}(Y_r^n)$ for every $r\ge7$.
\end{enumerate}
\end{mainthm}

Parts~(i) and~(ii) are proved in Propositions~\ref{prop:codimension-two}
and~\ref{prop:product-codimension-two}, respectively. Part~(i), including
the case of nine points in $\PP^3$, was established in
\cite[Theorems~5.3--5.4 and Corollary~5.7]{CLO16} under the SHGH
conjecture for ten points in the plane; we remove this assumption,
thereby answering \cite[Question~5.8]{CLO16}. Part~(ii) strengthens the
failure of fibre generation in the same range, proved in
\cite[Proposition~4.1]{BU26}.

\medskip
\noindent\textit{Conventions.} All varieties are integral and projective
over $\C$.

\medskip
\noindent\textit{Acknowledgements.} The authors used the AI model
GPT-6 Astra (OpenAI) to help revise the exposition of this paper, 
the organization of some sections and the preparation of several figures. 
The mathematical content is the authors' own, and they take full responsibility for it.

\section{Maximal multipoint Seshadri constants}\label{sec:preliminaries}


\subsection{Seshadri constants and very general points}\label{subsec:statement}

We keep the notation of the introduction: $L$ is an ample line bundle on a
smooth projective variety $Y$ of dimension $n$, and $\pi\colon X\to Y$ is
the blow-up of distinct points $p_1,\ldots,p_r\in Y$, with exceptional
divisors $E_1,\ldots,E_r$. Besides its definition in terms of nef classes,
the multipoint Seshadri constant can be computed on curves:
\[
 \eps(L;p_1,\ldots,p_r)
 =\inf_\Gamma\frac{L\cdot\Gamma}{\sum_i\mult_{p_i}\Gamma},
\]
where $\Gamma$ runs through the integral curves containing at least one of
the points. The upper bound $\eps(L;p_1,\ldots,p_r)\le(L^n/r)^{1/n}$ comes
from the identity
\begin{equation}\label{eq:volume}
 \Bigl(\pi^*L-\eps\sum_iE_i\Bigr)^n=L^n-r\eps^n ,
\end{equation}
since a nef class has nonnegative top self-intersection.
A property holds for \emph{very general} points $p_1,\ldots,p_r$ if it holds
for all configurations outside a countable union of proper Zariski-closed
subsets of
\[
 U_r(Y)=\{(p_1,\ldots,p_r)\in Y^r:\ p_i\ne p_j\text{ for }i\ne j\}.
\]
This section is devoted to the proof of Theorem~\ref{thm:maximality}.
Throughout, we write
\[
 w=\Bigl(\frac{L^n}{r}\Bigr)^{1/n},
 \qquad\text{so that}\qquad
 rw^n=L^n ,
\]
and the hypothesis $r>C^nL^n$ reads $w<1/C$. We follow
\cite[Sections~3--6]{OAI26c}; the argument also works for $n=2$.

\subsection{Outline of the proof}\label{subsec:outline}

By \eqref{eq:volume}, we only have to prove that
$\eps(L;p_1,\ldots,p_r)\ge w$ for very general points. We obtain this from
sections of $kL$ with prescribed jets. We say that $H^0(Y,kL)$
\emph{separates $m$-jets} at $p_1,\ldots,p_r$ if the natural map
\[
 H^0(Y,kL)\longrightarrow\bigoplus_{i=1}^r kL\otimes\mathcal O_{Y,p_i}/\m_{p_i}^{m+1}
\]
is surjective (see \S\ref{subsec:notation}). In this case
$kL\cdot\Gamma\ge m\sum_i\mult_{p_i}\Gamma$ for every integral curve $\Gamma$
(Lemma~\ref{lem:curves}), so $\eps(L;p_1,\ldots,p_r)\ge m/k$. Since jet
separation at one configuration implies jet separation at a general one,
Theorem~\ref{thm:maximality} follows from the statement
\begin{equation}\tag{$\star$}\label{eq:star}
 \parbox{.84\linewidth}{\itshape for every real number $\theta$ with
 $0<\theta<w$ and every $k\gg0$, the space $H^0(Y,kL)$ separates
 $\lfloor k\theta\rfloor$-jets at some $r$ distinct points of $Y$}
\end{equation}
(see \S\ref{subsec:step4}). This is the most one can ask for:
$h^0(Y,kL)\sim L^nk^n/n!$, while $m$-jets at $r$ points impose
$r\binom{m+n}n\sim rm^n/n!$ conditions, and the two numbers agree to first
order exactly when $m=kw$. 
We establish \eqref{eq:star} in the first three steps
and deduce Theorem~\ref{thm:maximality}
in the fourth.
\begin{enumerate}[label=\textbf{Step~\arabic*.},leftmargin=*]
 \item (\S\ref{subsec:step1}) A flag valuation attaches to each nonzero
 section of $kL$ an exponent in $\Z^n_{\ge0}$. The set $S_k$ of these
 exponents has $h^0(Y,kL)$ elements and lies in $kP_0$, where $P_0$ is an
 explicit simplex of volume $L^n/n!$. If the monomials with exponents in
 $S_k$ separate $m$-jets at $r$ points of the torus $(\C^*)^n$, then
 $H^0(Y,kL)$ separates $m$-jets at $r$ points of $Y$.
 \item (\S\ref{subsec:step2}) A sequence of \emph{moves} transforms $S_k$
 into a set $F_k$ with the same number of elements, contained in $kP$, where
 $P=\Delta(w,\ldots,w,rw)$ is the simplex with intercepts $w,\ldots,w,rw$ on
 the coordinate axes; it has the same volume as $P_0$. Moves can only make
 interpolation harder: if the monomials with exponents in $F_k$ separate
 $m$-jets at $r$ points of the torus, so do those with exponents in $S_k$.
 \item (\S\ref{subsec:step3}) Since $(F_k)$ is additive and
 $\#F_k\sim\#(kP\cap\Z^n)$, for every compact set $K$ in the interior of $P$
 we have $kK\cap\Z^n\subset F_k$ for $k\gg0$. Hence, for
 $m=\lfloor k\theta\rfloor$, $F_k$ contains a translate of an explicit set
 $J_{r,m}\subset\frac{m+1}wP$ whose monomials separate $m$-jets at $r$
 points of the torus.
 \item (\S\ref{subsec:step4}) We use jet separation
to bound the intersection numbers of curves
with $L$, and then pass to very general
configurations of points to conclude the proof
of Theorem~\ref{thm:maximality}.
\end{enumerate}

\subsection{Notation and jet separation}\label{subsec:notation}

\subsubsection*{Simplices}
For positive real numbers $\ell_1,\ldots,\ell_n$ let
\[
 \Delta(\ell_1,\ldots,\ell_n)
 =\Bigl\{u\in\R_{\ge0}^n:\ \sum_{i=1}^n\frac{u_i}{\ell_i}\le1\Bigr\},
\]
the simplex with vertices $0,\ell_1e_1,\ldots,\ell_ne_n$, where
$e_1,\ldots,e_n$ is the standard basis. We call $\ell_i$ its $i$-th
\emph{intercept}; its volume is $\ell_1\cdots\ell_n/n!$.

\subsubsection*{Monomials}
For a finite set $S\subset\Z^n$, let $\M(S)$ be the complex vector space
spanned by the Laurent monomials $x^u=x_1^{u_1}\cdots x_n^{u_n}$ with $u\in S$.
It is a space of functions on the torus $(\C^*)^n$, of dimension $\#S$. A
sequence $(S_k)_{k\ge1}$ of finite subsets of $\Z^n$ is \emph{additive} if
$S_k+S_l\subset S_{k+l}$ for all $k,l\ge1$.

\subsubsection*{Slices}
Some constructions act on the first $n_1$ coordinates only, and carry the
remaining $n_2=n-n_1$ coordinates along as labels. We then write
$\Z^n=\Z^{n_1}\times\Z^{n_2}$ and $x=(x',x'')$. The \emph{slice} of $S$ with
\emph{label} $\gamma\in\Z^{n_2}$ is
\[
 S^\gamma=\{u\in\Z^{n_1}:(u,\gamma)\in S\},
 \qquad\text{so that}\qquad
 \M(S)=\bigoplus_\gamma\M(S^\gamma)\,x''^\gamma .
\]

\subsubsection*{Jet separation}
Let $V$ be a finite-dimensional space of holomorphic functions on a complex
manifold $W$. We say that $V$ \emph{separates $m$-jets} at distinct points
$p_1,\ldots,p_N\in W$ if the map
$V\to\bigoplus_{j=1}^N\mathcal O_{W,p_j}/\m_{p_j}^{m+1}$ is surjective; for
sections of a line bundle we use local frames at the points. When the points
are not named, as in ``$V$ separates $m$-jets at $N$ distinct points of
$W$'', we mean that such points exist. In local coordinates, the map is given
by a matrix with one column for each element of a basis of $V$ and one row
for each partial derivative of order at most $m$ at each point; it is
surjective if and only if some minor whose order is the number of rows is
nonzero. This gives three elementary properties.
\begin{enumerate}[label=(J\arabic*),leftmargin=*]
 \item \emph{Invariance.} If $\Phi\colon W'\to W$ is a biholomorphism onto an
 open subset, then $\Phi^*V$ separates $m$-jets at points $p'_j$ if and only
 if $V$ separates $m$-jets at the points $\Phi(p'_j)$. Jet
 separation is also preserved if $V$ is multiplied by a nowhere vanishing
 function, or enlarged.
 \item \emph{Limits.} If $\langle f_1,\ldots,f_d\rangle$ separates $m$-jets
 at $p_1,\ldots,p_N$, and $f_{i,\tau}\to f_i$ uniformly on a neighbourhood
 of the points as $\tau\to0$, then $\langle f_{1,\tau},\ldots,f_{d,\tau}\rangle$
 separates $m$-jets at $p_1,\ldots,p_N$ for $\tau$ small. Indeed, all
 derivatives converge by the Cauchy estimates, so a nonzero minor stays
 nonzero.
 \item \emph{Moving the points.} If $W$ is connected and $V$ separates
 $m$-jets at $N$ distinct points of $W$, then it does so at $N$ distinct
 points of any nonempty open subset of $W$. Indeed, the $N$-tuples of
 distinct points of $W$ form a connected manifold, in which those where jet
 separation fails form an analytic subset, locally the common zero locus of
 the minors above. This subset is proper, hence nowhere dense.
\end{enumerate}

\subsection{Step 1: from sections to monomials}\label{subsec:step1}

\tikzset{
  reshape region/.style={draw=blue!60!black,fill=blue!8,
    line width=.7pt,line join=round},
  reshape axis/.style={draw=black!60,line width=.45pt,->},
  reshape chord/.style={draw=blue!60!black,line width=1.15pt},
  lattice/.style={fill=blue!60!black},
  lattice free/.style={fill=white,draw=blue!60!black,line width=.5pt}
}

Sections of $kL$ are hard to handle directly, while spaces of monomials are
completely explicit; this step passes from the former to the latter. Near a
point $o\in Y$, a section is a power series in local coordinates $z$, and once
the monomials are ordered it has a least exponent. By Gaussian elimination, a
space of sections has a basis with distinct least exponents, so it has
exactly as many least exponents as its dimension. Moreover, if we zoom in at
$o$, rescaling the coordinates with suitable weights, each element of such a
basis looks more and more like its least monomial. Since jet separation is
an open condition, the sections separate jets as soon as their least
monomials do (Lemma~\ref{lem:degeneration}). Finally, we order the monomials
by means of a flag of subvarieties of $Y$, which confines the least exponents
of the sections of $kL$ to an explicit simplex $kP_0$ (Lemma~\ref{lem:flag}).

\subsubsection*{Monomial orders}
A \emph{monomial order} on $\Z^{n_1}_{\ge0}$ is a total order $\prec$,
compatible with addition, in which every nonempty subset has a least
element. Then $0$ is the least element, so $u\preceq u+v$ for all $u,v$; that
is, $\prec$ refines the coordinatewise order $\le$. The \emph{least exponent}
of a nonzero power series $\varphi=\sum_uc_uz^u$ is the least element of its
support $\operatorname{supp}\varphi=\{u:c_u\ne0\}$. We use two kinds of
orders: the lexicographic order, in which $u\prec v$ when the first nonzero
coordinate of $v-u$ is positive, and the orders given by a weight
$\lambda\in\R^{n_1}_{>0}$, in which $u\prec v$ when
$\langle\lambda,u\rangle<\langle\lambda,v\rangle$, ties being broken in a
fixed way.

Weight orders behave well under rescaling: replacing each $z_i$ by
$\tau^{\lambda_i}z_i$ multiplies $z^u$ by $\tau^{\langle\lambda,u\rangle}$,
so that, as $\tau\to0$, the term of least weight dominates. The next lemma
says that, on finitely many power series, every monomial order looks like a
weight order. The picture shows the support of a power series $\varphi$ in
two variables (dots), its minimal elements for $\le$ (larger dots), the
points that dominate the support (shaded), and the least exponent
$u_\varphi$ for the lexicographic order. The dashed line
$\{\langle\lambda,u\rangle=\langle\lambda,u_\varphi\rangle\}$, with
$\lambda=(1,1/5)$, leaves the rest of the support on one side, so $u_\varphi$
is also the least exponent for the weight $\lambda$.

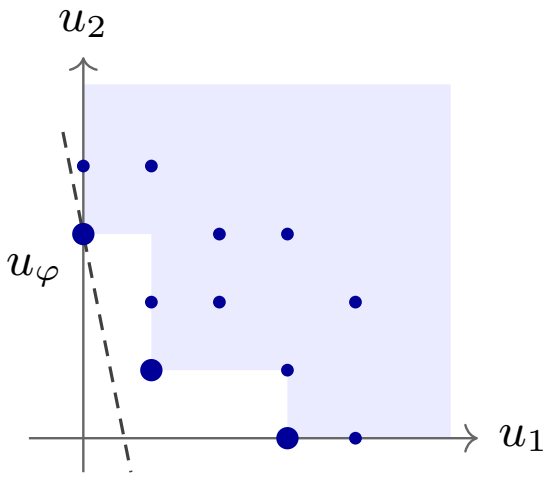
\begin{center}
\begin{tikzpicture}[font=\footnotesize,x=.45cm,y=.45cm]
  \fill[blue!8] (0,5.2)--(0,3)--(1,3)--(1,1)--(3,1)--(3,0)--(5.4,0)
    --(5.4,5.2)--cycle;
  \draw[reshape axis] (-.8,0)--(5.8,0) node[right] {$u_1$};
  \draw[reshape axis] (0,-.5)--(0,5.6) node[above] {$u_2$};
  \draw[black!75,densely dashed,line width=.6pt] (-.3,4.5)--(.7,-.5);
  \foreach \p in {(0,4),(1,2),(2,2),(1,4),(2,3),(3,1),(3,3),(4,0),(4,2)}
    \fill[lattice] \p circle (1.2pt);
  \foreach \p in {(0,3),(1,1),(3,0)}
    \fill[lattice] \p circle (2.1pt);
  \node[below left] at (0,3) {$u_\varphi$};
\end{tikzpicture}
\end{center}

\begin{lemma}\label{lem:weight-approximation}
Let $\prec$ be a monomial order on $\Z_{\ge0}^{n_1}$, and let $\Phi$ be a
finite set of nonzero power series. There exists $\lambda\in\R_{>0}^{n_1}$
such that, for every $\varphi\in\Phi$, its least exponent $u_\varphi$ is the
unique minimizer of $u\mapsto\langle\lambda,u\rangle$ on
$\operatorname{supp}\varphi$.
\end{lemma}

\begin{proof}
Let $M_\varphi$ be the set of minimal elements
of $\operatorname{supp}\varphi$ with respect to
the coordinatewise order $\le$.
By Dickson's lemma, $M_\varphi$ is finite and
every element of $\operatorname{supp}\varphi$ dominates an element of
$M_\varphi$; moreover $u_\varphi\in M_\varphi$, since $\prec$ refines $\le$.
Set
\[
 D=\{e_1,\ldots,e_{n_1}\}
 \cup\bigcup_{\varphi\in\Phi}
 \{v-u_\varphi:v\in M_\varphi\setminus\{u_\varphi\}\}.
\]
Each $d\in D$ has the form $v_d-u_d$ with $u_d\prec v_d$. Hence
$0\notin\operatorname{conv}(D)$: otherwise, since $D\subset\Z^{n_1}$, there
would be integers $n_d\ge0$, not all zero, with
$\sum_dn_du_d=\sum_dn_dv_d$, whereas compatibility with addition gives
$\sum_dn_du_d\prec\sum_dn_dv_d$. By strict separation there is $\lambda$
with $\langle\lambda,d\rangle>0$ for every $d\in D$. Then all coordinates of
$\lambda$ are positive, and $u_\varphi$ is the unique minimizer of
$\langle\lambda,\cdot\rangle$ on $M_\varphi$. Finally, for
$u\in\operatorname{supp}\varphi$ choose $v\in M_\varphi$ with $v\le u$; then
$\langle\lambda,u_\varphi\rangle\le\langle\lambda,v\rangle\le\langle\lambda,u\rangle$,
and one of the inequalities is strict if $u\ne u_\varphi$.
\end{proof}

\subsubsection*{Valuations}
Let $z=(z_1,\ldots,z_{n_1})$ be coordinates centred at a point $o$ of a
complex manifold, and let $\prec$ be a monomial order. The \emph{valuation}
$\nu(\varphi)\in\Z^{n_1}_{\ge0}$ of a nonzero germ $\varphi$ of holomorphic
function at $o$ is the least exponent of its expansion in $z$. For a vector
space $V$ of germs we write $\nu(V)=\{\nu(\varphi):0\ne\varphi\in V\}$. The
least term of a product is the product of the least terms, so
\begin{equation}\label{eq:in-additive}
 \nu(\varphi\psi)=\nu(\varphi)+\nu(\psi).
\end{equation}
In particular $\nu$ vanishes on units, so it is also defined on germs of
sections of a line bundle, through any local frame.

\subsubsection*{The degeneration lemma}
The next lemma is the heart of this step. Part~(i) is linear algebra.
Part~(ii) says that $V$ \emph{degenerates} to the space spanned by the
monomials $z^uy^\gamma$, $(u,\gamma)\in\nu(V)$: after the rescaling
$z_i\mapsto\tau^{\lambda_i}z_i$ given by
Lemma~\ref{lem:weight-approximation}, a suitable basis of $V$ converges to
these monomials as $\tau\to0$, after normalization, and jet separation
passes from the limit to
$V$ by (J2). The variables $y=(y_1,\ldots,y_{n_2})$ are spectators: the
valuation acts on the coordinates $z$, and the exponent $\gamma$ of $y$ is
carried along as a label. Step~1 only needs the case $n_2=0$; the general
case is used in Step~2.

\begin{lemma}\label{lem:degeneration}
Let $U$ be a connected complex manifold and $o\in U$, with coordinates
$z=(z_1,\ldots,z_{n_1})$ centred at $o$, and let $\nu$ be the valuation
defined by $z$ and a monomial order on $\Z_{\ge0}^{n_1}$. For each $\gamma$
in a finite set $G\subset\Z^{n_2}$, let $V_\gamma$ be a finite-dimensional
space of holomorphic functions on $U$, and put
\[
 V=\bigoplus_{\gamma\in G}V_\gamma\,y^\gamma,
 \qquad
 \nu(V)=\{(\nu(\varphi),\gamma):\gamma\in G,\ 0\ne\varphi\in V_\gamma\}.
\]
\begin{enumerate}
 \item[(i)] Each $V_\gamma$ has a basis whose elements have pairwise distinct
 valuations. In particular, $\#\nu(V)=\dim V$.
 \item[(ii)] If the monomials $z^uy^\gamma$, $(u,\gamma)\in\nu(V)$, separate
 $m$-jets at $N$ distinct points of $\C^{n_1}\times(\C^*)^{n_2}$, then $V$
 separates $m$-jets at $N$ distinct points of $U\times(\C^*)^{n_2}$.
\end{enumerate}
\end{lemma}

\begin{proof}
Since $U$ is connected, every nonzero element of $V_\gamma$ has a nonzero
germ at $o$, so its valuation is defined.

(i) Fix $\gamma$. Elements of $V_\gamma$ with pairwise distinct valuations
are linearly independent, since in a nontrivial linear combination the
least of their least terms cannot cancel. Thus $\nu(V_\gamma)$ has at most
$\dim V_\gamma$ elements.
For each $u\in\nu(V_\gamma)$ choose $\varphi_u\in V_\gamma$ with
$\nu(\varphi_u)=u$. If the $\varphi_u$ did not span $V_\gamma$, we could
choose $h$ outside their span with $\nu(h)$ maximal; subtracting from $h$ a
multiple of $\varphi_{\nu(h)}$ would give an element outside the span with
larger valuation. Hence the $\varphi_u$ form a basis, and
$\#\nu(V)=\sum_\gamma\dim V_\gamma=\dim V$.

(ii) By (J1), we identify $U$ with a neighbourhood of $0\in\C^{n_1}$ through
$z$. Let $\Phi$ be the union of the bases in (i), choose $\lambda$ as in
Lemma~\ref{lem:weight-approximation}, and for $\tau>0$ put
\[
 \Psi_\tau(z,y)=(\tau^{\lambda_1}z_1,\ldots,\tau^{\lambda_{n_1}}z_{n_1},y).
\]
If $\varphi=\sum_{u'}c_{u'}z^{u'}\in\Phi$ has valuation $u$, then
\[
 \frac{\varphi(\tau^{\lambda_1}z_1,\ldots,\tau^{\lambda_{n_1}}z_{n_1})}
      {c_u\,\tau^{\langle\lambda,u\rangle}}
 =z^u+\sum_{u'\ne u}\frac{c_{u'}}{c_u}\,
 \tau^{\langle\lambda,u'-u\rangle}z^{u'},
\]
and all exponents $\langle\lambda,u'-u\rangle$ are positive. Fix a compact
polydisc $K$, and $\tau_0>0$ such that $\Psi_{\tau_0}(K)$ lies in a polydisc
of absolute convergence of $\varphi$. For $\tau\le\tau_0$, the terms of the
sum are bounded on $K$ by those of a convergent series independent of
$\tau$, and each tends to $0$; hence the sum tends to $0$ uniformly on $K$.
Multiplying by $y^\gamma$, we obtain a basis of $\Psi_\tau^*V$ converging
uniformly on compact sets to the monomials $z^uy^\gamma$,
$(u,\gamma)\in\nu(V)$. By (J2), $\Psi_\tau^*V$ separates $m$-jets at the
given $N$ points for $\tau$ small, and by (J1), $V$ separates $m$-jets at
their images under $\Psi_\tau$. These are distinct and, since all
$\lambda_i$ are positive, lie in $U\times(\C^*)^{n_2}$ for $\tau$ small.
\end{proof}

\subsubsection*{The flag valuation}
Choose general divisors $H_1,\ldots,H_{n-1}\in|qL|$ and put
$Y_i=H_1\cap\cdots\cap H_i$. By Bertini's theorem, $Y_i$ is smooth and
irreducible of codimension $i$. In particular $Y_{n-1}$ is a smooth curve,
and
\begin{equation}\label{eq:degree-on-curve}
 \deg\bigl(L|_{Y_{n-1}}\bigr)=L\cdot(qL)^{n-1}=q^{n-1}L^n .
\end{equation}
Fix $o\in Y_{n-1}$ and coordinates $z$ centred at $o$ such that
$Y_i=\{z_1=\cdots=z_i=0\}$ near $o$; for instance $z_i=h_i/e$ for $i<n$,
where $h_i\in H^0(Y,qL)$ defines $H_i$ and $e$ is a local frame of $qL$. The
\emph{flag valuation} $\nu_{Y_\bullet}$ is the valuation defined by $z$ and
the lexicographic order \cite[\S1.1]{LM09}. Put
\[
 S_k=\nu_{Y_\bullet}\bigl(H^0(Y,kL)\bigr)\subset\Z^n_{\ge0}.
\]
To see why the exponents in $S_k$ lie in
a bounded region, consider first the case
of a surface, $n=2$. Then
$Y_1=H_1$ is a curve through $o$, and the valuation $u=(u_1,u_2)$ of a
section $s$ of $kL$ is computed in two stages: $u_1$ is the order of
vanishing of $s$ along $H_1$, and $u_2$ is the order of vanishing at $o$ of
the restriction to $H_1$ of $s/h_1^{u_1}$, which is a section of
$(k-qu_1)L$. Since $L$ has degree $qL^2$ on $H_1$, this restriction has at
most $(k-qu_1)qL^2$ zeros, so $u_2\le(k-qu_1)qL^2$. In the picture, $u$ lies
on the column over $u_1$, whose height is this degree; hence
$u\in k\Delta(1/q,qL^2)$, which is $kP_0$ for $n=2$. In general one repeats
the argument along the flag.

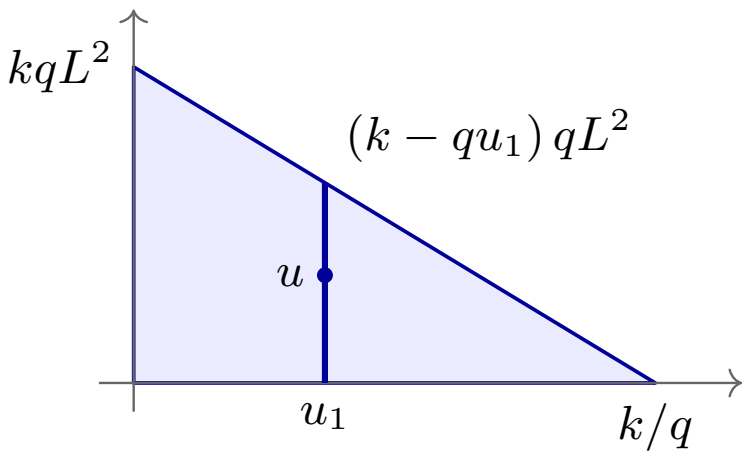
\begin{center}
\begin{tikzpicture}[font=\footnotesize,x=1.15cm,y=.95cm]
  \draw[reshape region] (0,0)--(3,0)--(0,2.2)--cycle;
  \draw[reshape axis] (-.2,0)--(3.5,0);
  \draw[reshape axis] (0,-.2)--(0,2.6);
  \draw[reshape chord] (1.1,0)--(1.1,1.3933);
  \fill[lattice] (1.1,.75) circle (1.5pt);
  \node[left] at (1.1,.75) {$u$};
  \node[below] at (1.1,0) {$u_1$};
  \node[below] at (3,0) {$k/q$};
  \node[left] at (0,2.2) {$kqL^2$};
  \node[above right] at (1.1,1.3933) {$(k-qu_1)\,qL^2$};
\end{tikzpicture}
\end{center}

\begin{lemma}\label{lem:flag}
Let $P_0=\Delta(1/q,\ldots,1/q,\,q^{n-1}L^n)$.
\begin{enumerate}[label=(\alph*),leftmargin=*]
 \item The sequence $(S_k)$ is additive, and $\#S_k=h^0(Y,kL)$.
 \item $S_k\subset kP_0$.
 \item If $\M(S_k)$ separates $m$-jets at $N$ distinct points of $(\C^*)^n$,
 then $H^0(Y,kL)$ separates $m$-jets at $N$ distinct points of $Y$.
\end{enumerate}
\end{lemma}

\begin{proof}
(a), (c) The product of a section of $kL$ and a section of $lL$ is a section
of $(k+l)L$, so $(S_k)$ is additive by \eqref{eq:in-additive}. The rest
follows from Lemma~\ref{lem:degeneration} with $n_1=n$ and $n_2=0$, applied
to $V=H^0(Y,kL)$, written in a local frame of $L$ on a connected coordinate
neighbourhood of $o$.

(b) Let $s\in H^0(Y,kL)$ be nonzero and $u=\nu_{Y_\bullet}(s)$. Since the
order is lexicographic and $z_1=h_1/e$, $u_1$ is the order of vanishing of
$s$ along the irreducible divisor $H_1$. Hence $s=h_1^{u_1}s_1$, where
$s_1\in H^0(Y,(k-qu_1)L)$ does not vanish identically on $Y_1$, and
$(u_2,\ldots,u_n)$ is the valuation of $s_1|_{Y_1}$ defined by the flag
$Y_1\supset\cdots\supset Y_{n-1}\ni o$, that is, by the restrictions of
$z_2,\ldots,z_n$ to $Y_1$. As $Y_2$ is cut out on $Y_1$ by a section of
$qL$, we can repeat the argument on $Y_1$, and so on. After $n-1$ steps we
obtain a nonzero section of $(k-q\sum_{i<n}u_i)L$ on the curve $Y_{n-1}$
vanishing to order $u_n$ at $o$. By \eqref{eq:degree-on-curve},
\[
 u_n\le\Bigl(k-q\sum_{i<n}u_i\Bigr)q^{n-1}L^n ,
 \qquad\text{that is,}\qquad
 \sum_{i<n}\frac{u_i}{1/q}+\frac{u_n}{q^{n-1}L^n}\le k ,
\]
which means $u\in kP_0$.
\end{proof}

\subsection{Step 2: reshaping the simplex}\label{subsec:step2}

By Lemma~\ref{lem:flag}, to establish
\eqref{eq:star} we have to find, for every
$0<\theta<w$ and $k\gg0$, $r$ points of the
torus at which the monomials with exponents
in $S_k$ separate $m$-jets, where
$m=\lfloor k\theta\rfloor$.
We know little about $S_k$: it has
$h^0(Y,kL)\sim\vol(P_0)k^n$ elements, it lies in $kP_0$, and the sequence
$(S_k)$ is additive. On the other hand, we shall see in Step~3 that monomials
separate $m$-jets at $r$ points as soon as their exponents contain a
translate of an explicit set $J_{r,m}$, which is contained in the multiple
$\frac{m+1}{w}P$ of the simplex
\[
 P=\Delta(w,\ldots,w,rw).
\]
This simplex has the same volume as $P_0$, but it is $r$ times longer in the
last direction than in the others, while $P_0$ has a different shape. So we
change the shape of $S_k$ without changing its size: we transform it into a
set $F_k\subset kP$ with the same number of elements, by operations, called
\emph{moves}, which can only make interpolation harder.

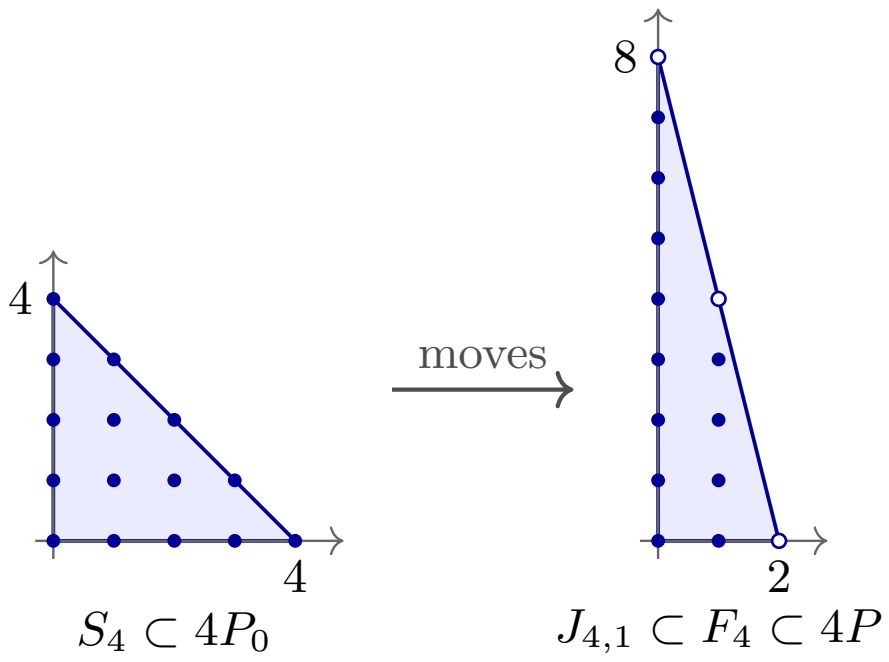
\begin{center}
\begin{tikzpicture}[font=\footnotesize,x=.4cm,y=.4cm]
  \draw[reshape region] (0,0)--(4,0)--(0,4)--cycle;
  \draw[reshape axis] (-.3,0)--(4.8,0);
  \draw[reshape axis] (0,-.3)--(0,4.8);
  \foreach \p in {(0,0),(1,0),(2,0),(3,0),(4,0),(0,1),(1,1),(2,1),(3,1),
                  (0,2),(1,2),(2,2),(0,3),(1,3),(0,4)}
    \fill[lattice] \p circle (1.3pt);
  \node[below] at (4,0) {$4$};
  \node[left] at (0,4) {$4$};
  \node at (2,-1.5) {$S_4\subset4P_0$};
  \draw[->,thick,black!70] (5.6,2.5)--node[above]{moves}(8.6,2.5);
  \begin{scope}[shift={(10,0)}]
    \draw[reshape region] (0,0)--(2,0)--(0,8)--cycle;
    \draw[reshape axis] (-.3,0)--(2.8,0);
    \draw[reshape axis] (0,-.3)--(0,8.8);
    \foreach \j in {0,...,7} \fill[lattice] (0,\j) circle (1.3pt);
    \foreach \j in {0,...,3} \fill[lattice] (1,\j) circle (1.3pt);
    \foreach \p in {(0,8),(1,4),(2,0)}
      \filldraw[lattice free] \p circle (1.3pt);
    \node[below] at (2,0) {$2$};
    \node[left] at (0,8) {$8$};
    \node at (1,-1.5) {$J_{4,1}\subset F_4\subset4P$};
  \end{scope}
\end{tikzpicture}
\end{center}

The picture shows the simplest case: $Y=\mathbb P^2$, $L=\mathcal O(1)$,
$k=r=4$ and $m=1$. Here $S_4$ consists of the $15$ lattice points of
$4P_0=\Delta(4,4)$, the exponents of the polynomials of degree at most $4$,
and $P=\Delta(1/2,2)$. A unimodular map followed by two compressions (see
below) transforms $S_4$ into the $15$ lattice points $F_4$ of
$4P=\Delta(2,8)$, and the $12$ filled ones form $J_{4,1}$. Its monomials
separate $1$-jets at $4$ points of the torus (Lemma~\ref{lem:hermite});
hence so do the monomials with exponents in $F_4$, then, by (M3) below,
those with exponents in $S_4$, and finally quartics separate $1$-jets at $4$
points of $\mathbb P^2$. For larger $r$, such as those of
Theorem~\ref{thm:maximality}, the nodal move is needed as well.

\begin{definition}\label{def:admissible}
Let $\Lambda\subset\Z^n$ be a submonoid. A \emph{move} on $\Lambda$ assigns
to each finite set $S\subset\Lambda$ a finite set $T(S)\subset\Z^n$ such
that, for all finite $S,S'\subset\Lambda$:
\begin{enumerate}[label=(M\arabic*),leftmargin=*]
 \item $\#T(S)=\#S$;
 \item $T(S)\subset T(S')$ if $S\subset S'$, and $T(S)+T(S')\subset T(S+S')$;
 \item for all $m\ge0$ and $N\ge1$, if $\M(T(S))$ separates $m$-jets at $N$
 distinct points of $(\C^*)^n$, then so does $\M(S)$, possibly at different
 points.
\end{enumerate}
\end{definition}

Property (M1) says that a move keeps the number of exponents, that is, the
dimension of the space of monomials; (M2) makes it compatible with products;
(M3) says that interpolation can only become harder. Moves can be composed
whenever the values of the first lie in the domain of the second, and they
send additive sequences to additive sequences, since
$T(S_k)+T(S_l)\subset T(S_k+S_l)\subset T(S_{k+l})$. We use two kinds of
moves: unimodular transformations of the exponent lattice, which come from
automorphisms of the torus, and local holomorphic changes of coordinates
followed by passage to least exponents, which come from degenerations as in
Lemma~\ref{lem:degeneration}. The nodal move and the compressions are of the
second kind.

\subsubsection*{Unimodular moves}

\begin{lemma}\label{lem:unimodular}
For $g\in\operatorname{GL}_n(\Z)$, the map $S\mapsto g(S)$ is a move on
$\Z^n$.
\end{lemma}

\begin{proof}
Properties (M1) and (M2) are clear. For (M3), let $\varphi_g$ be the
automorphism of $(\C^*)^n$ given by $\varphi_g(x)=(x^{ge_1},\ldots,x^{ge_n})$.
Then $x^u\circ\varphi_g=x^{gu}$, so $\M(g(S))=\varphi_g^*\M(S)$, and (J1)
applies.
\end{proof}

\subsubsection*{Coordinate changes and least exponents}
The next move writes the functions of $\M(S)$ in new local coordinates, where
they become convergent power series, and replaces them by the monomials with
their least exponents. By Lemma~\ref{lem:degeneration}, $\M(S)$ degenerates
to the space spanned by the new monomials, and this gives (M3).

\begin{lemma}\label{lem:valuation-move}
Let $\Omega\subset\C^{n_1}$ be a connected open set containing
$(\C^*)^{n_1}$, and $\Lambda'\subset\Z^{n_1}$ a submonoid whose monomials are
holomorphic on $\Omega$. Fix $o\in\Omega$, a germ of biholomorphism
$\Phi\colon(\Omega,o)\to(\C^{n_1},0)$, and the valuation $\nu$ at $0$
defined by the standard coordinates of $\C^{n_1}$ and a monomial order. For
a finite set $S\subset\Lambda'\times\Z^{n_2}$ put
\[
 T_{\Phi,\nu}(S)=\{(\nu(f\circ\Phi^{-1}),\gamma):
   \gamma\in\Z^{n_2},\ 0\ne f\in\M(S^\gamma)\}.
\]
Then $T_{\Phi,\nu}$ is a move on $\Lambda'\times\Z^{n_2}$, with values in
$\Z_{\ge0}^{n_1}\times\Z^{n_2}$.
\end{lemma}

\begin{proof}
Choose a connected neighbourhood $U\subset\Omega$ of $o$ on which $\Phi$ is
biholomorphic, and use $\Phi$ as coordinates on $U$: the valuation they
define is $f\mapsto\nu(f\circ\Phi^{-1})$. Since $\Omega$ is connected,
restriction to $U$ is injective on each $\M(S^\gamma)$. Apply
Lemma~\ref{lem:degeneration} on $U$, with $z=\Phi$ and $y=x''$, to
$\M(S)=\bigoplus_\gamma\M(S^\gamma)\,x''^\gamma$: the set $\nu(V)$ of that
lemma is $T_{\Phi,\nu}(S)$. Part~(i) gives
$\#T_{\Phi,\nu}(S)=\dim\M(S)=\#S$, which is (M1). In (M2), monotonicity is
clear, and the second assertion follows from
$fg\in\M\bigl((S+S')^{\gamma+\delta}\bigr)$ and
$\nu(fg\circ\Phi^{-1})=\nu(f\circ\Phi^{-1})+\nu(g\circ\Phi^{-1})$ for nonzero
$f\in\M(S^\gamma)$ and $g\in\M(S'^\delta)$. For (M3), if
$\M(T_{\Phi,\nu}(S))$ separates $m$-jets at $N$ distinct points of
$(\C^*)^n$, part~(ii) shows that $\M(S)$ separates $m$-jets at $N$ distinct
points of $U\times(\C^*)^{n_2}$, and then, by (J3), at $N$ distinct points of
$(\C^*)^{n_1+n_2}$.
\end{proof}

\subsubsection*{The nodal move}
Let $g=x_2^2-x_1^2(1+x_1)$ be the nodal cubic, and let
\begin{equation}\label{eq:nodal-map}
 \Phi\colon(x_1,x_2)\longmapsto
 \bigl(x_2-x_1\sqrt{1+x_1},\ x_2+x_1\sqrt{1+x_1}\bigr),
\end{equation}
with the square root equal to $1$ at the origin. Since $\det D\Phi(0)=-2$,
$\Phi$ is a local biholomorphism at $0$. In the coordinates
$(\xi,\eta)=\Phi(x_1,x_2)$ the cubic becomes $g=\xi\eta$, so its two branches
at the origin are the coordinate axes.

\begin{definition}\label{def:nodal-move}
Let $a,b>0$, and let $\nu$ be the valuation at $0$ given by the weight
$\lambda(u)=u_1/a+u_2/b$, with ties broken by $u_2$. The \emph{nodal move
with weights $(a,b)$} is the move $T_{\Phi,\nu}$ of
Lemma~\ref{lem:valuation-move} given by $\Omega=\C^2$, $\Lambda'=\Z^2_{\ge0}$,
$o=0$ and the map $\Phi$ of \eqref{eq:nodal-map}. For $n>2$ it acts on the
first two coordinates, the others being labels.
\end{definition}

To compute nodal moves we use the parametrization
$\psi(v)=(v^2-1,\,v(v^2-1))$ of the cubic: its two branches at the origin
are traced by $\psi$ near $v=-1$ and near $v=1$. Along $\psi$ we have
$1+x_1=v^2$, and the square root in \eqref{eq:nodal-map}, which equals $1$
at the origin, is $-v$ near $v=-1$ and $v$ near $v=1$. Substituting,
\begin{equation}\label{eq:branches}
 \Phi(\psi(v))=
 \begin{cases}
  \bigl(2v(v^2-1),\,0\bigr) & \text{near } v=-1,\\[2pt]
  \bigl(0,\,2v(v^2-1)\bigr) & \text{near } v=1.
 \end{cases}
\end{equation}
Thus $\Phi$ straightens the two branches: the one traced near $v=-1$ becomes
the $\xi$-axis, the one traced near $v=1$ becomes the $\eta$-axis, and in
both cases the nonzero coordinate $2v(v^2-1)$ has a simple zero, so it is a
local parameter on the branch. The picture shows the real points of the
cubic and their images.

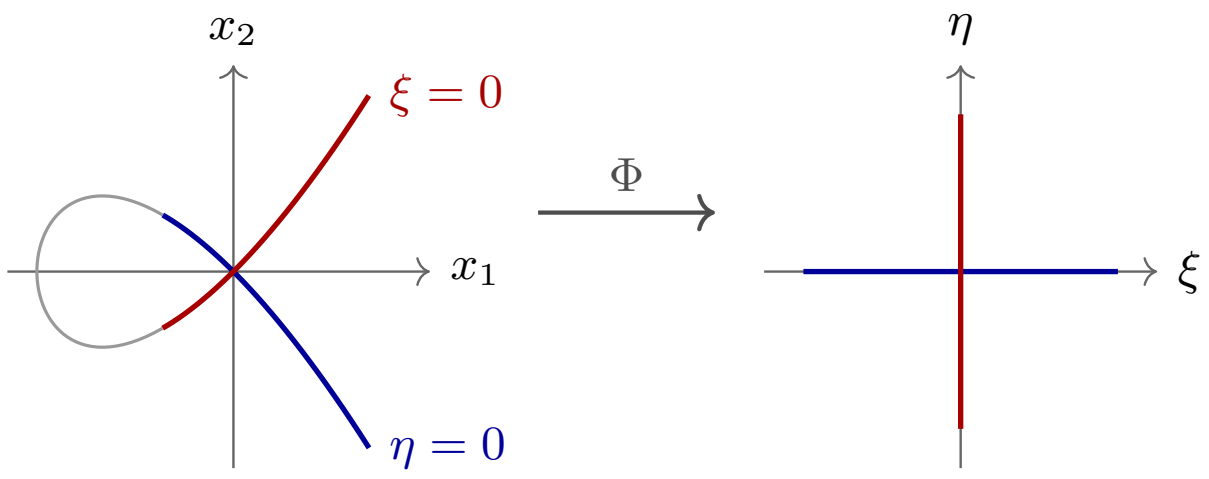
\begin{center}
\begin{tikzpicture}[font=\footnotesize,x=1.3cm,y=1.3cm]
  \draw[reshape axis] (-1.15,0)--(1,0) node[right] {$x_1$};
  \draw[reshape axis] (0,-1)--(0,1.05) node[above] {$x_2$};
  \draw[black!40,line width=.6pt,domain=-.8:.8,samples=60]
    plot ({\x*\x-1},{\x*(\x*\x-1)});
  \draw[blue!60!black,line width=1pt,domain=-1.3:-.8,samples=30]
    plot ({\x*\x-1},{\x*(\x*\x-1)});
  \draw[red!65!black,line width=1pt,domain=.8:1.3,samples=30]
    plot ({\x*\x-1},{\x*(\x*\x-1)});
  \node[blue!60!black,right] at (.69,-.9) {$\eta=0$};
  \node[red!65!black,right] at (.69,.9) {$\xi=0$};
  \draw[->,thick,black!70] (1.55,.3)--node[above]{$\Phi$}(2.45,.3);
  \begin{scope}[shift={(3.7,0)}]
    \draw[reshape axis] (-1,0)--(1,0) node[right] {$\xi$};
    \draw[reshape axis] (0,-1)--(0,1.05) node[above] {$\eta$};
    \draw[blue!60!black,line width=1pt] (-.8,0)--(.8,0);
    \draw[red!65!black,line width=1pt] (0,-.8)--(0,.8);
  \end{scope}
\end{tikzpicture}
\end{center}

Now let $f$ be a polynomial, and expand
$\widetilde f=f\circ\Phi^{-1}=\sum_{i,j}c_{ij}\xi^i\eta^j$ at the origin.
Its monomials are of three kinds: the pure powers of $\xi$, whose sum is
$\widetilde f(\xi,0)$; the pure powers of $\eta$, whose sum is
$\widetilde f(0,\eta)$; and the monomials divisible by $\xi\eta$. The first
two sums are the restrictions of $\widetilde f$ to the two axes, and they
are computed by $f\circ\psi$: since $f=\widetilde f\circ\Phi$,
\eqref{eq:branches} gives
\[
 f(\psi(v))=\widetilde f\bigl(2v(v^2-1),0\bigr)\ \text{near }v=-1,
 \qquad
 f(\psi(v))=\widetilde f\bigl(0,2v(v^2-1)\bigr)\ \text{near }v=1.
\]
As $2v(v^2-1)$ has a simple zero at $\pm1$, the order of
$\widetilde f(\xi,0)$ at $0$ is the order $\alpha$ of $f\circ\psi$ at $-1$,
and the order of $\widetilde f(0,\eta)$ at $0$ is the order $\beta$ of
$f\circ\psi$ at $1$. In other words, if $f\circ\psi\ne0$, the pure powers of
$\xi$ in $\widetilde f$ start with $\xi^\alpha$, those of $\eta$ start with
$\eta^\beta$, and all the other monomials are divisible by $\xi\eta$.

\begin{proposition}\label{prop:nodal-move}
Let $\ell_1,\ell_2>0$, $c=\min\{\ell_1/3,\ell_2/2\}$ and $\Theta=\ell_1\ell_2$,
let $a,b>0$ with $a+b=\Theta/c$, and let $T=T_{\Phi,\nu}$ be the nodal move
with weights $(a,b)$, where $\Phi$ is the map \eqref{eq:nodal-map}. Let
$Q=\operatorname{conv}\{(0,0),(a,0),(c,c),(0,b)\}$. Then, for every finite
$S\subset\Z^2_{\ge0}$ and every $\kappa\ge0$,
\[
 S\subset\kappa\Delta(\ell_1,\ell_2)
 \quad\Longrightarrow\quad
 T(S)\subset\kappa Q.
\]
\end{proposition}

\begin{proof}
Let $f\ne0$ be a polynomial supported in $\kappa\Delta(\ell_1,\ell_2)$:
we have to show that $\nu(f\circ\Phi^{-1})$ lies in $\kappa Q$. Think of
$\kappa$ as a budget: $f$ has weighted degree at most $\kappa$ for the
weights $(1/\ell_1,1/\ell_2)$. This degree is additive, and the cubic $g$
has weighted degree $\max\{2/\ell_2,3/\ell_1\}=1/c$.

\emph{Splitting off the cubic.} Write $f=g^jf_0$ with $g\nmid f_0$. The
factor $g^j$ uses $j/c$ of the budget, so $f_0$ is supported in
$s\Delta(\ell_1,\ell_2)$ with $s=\kappa-j/c\ge0$. Since $g=\xi\eta$ near the
origin, the factor $g^j$ contributes $(j,j)$ to the valuation:
\[
 \nu(f\circ\Phi^{-1})=(j,j)+\nu(\widetilde f_0),
 \qquad \widetilde f_0=f_0\circ\Phi^{-1}.
\]

\emph{The part without the cubic.} As $g$ is irreducible and does not divide
$f_0$, the restriction $F=f_0\circ\psi$ of $f_0$ to the cubic is a nonzero
polynomial in $v$. Since $x^u\circ\psi$ has degree
$2u_1+3u_2\le\max\{2\ell_1,3\ell_2\}\,(u_1/\ell_1+u_2/\ell_2)$ and
$\max\{2\ell_1,3\ell_2\}=\Theta/c=a+b$, we have $\deg F\le(a+b)s$. Let $\alpha$
and $\beta$ be the orders of $F$ at $-1$ and $1$. A nonzero polynomial has at
most as many roots as its degree, so
\[
 \alpha+\beta\le\deg F\le(a+b)s.
\]
Hence $\alpha\le as$ or $\beta\le bs$: at least one of the points
$(\alpha,0)$ and $(0,\beta)$ lies in
$s\Delta(a,b)=\{u\in\R^2_{\ge0}:\lambda(u)\le s\}$. 
By the discussion before
the proposition, both points belong to the support of $\widetilde f_0$. 
Since $\nu$ selects an exponent
of minimal weight, we have
\[
 \lambda(\nu(\widetilde f_0))
 \le \min\left\{\frac{\alpha}{a},
                 \frac{\beta}{b}\right\}
 \le s,
\]
so that $\nu(\widetilde f_0)\in s\Delta(a,b)$.
In the left picture, $(\alpha,0)$ lies
outside $s\Delta(a,b)$, so $(0,\beta)$ lies inside, and
$\nu(\widetilde f_0)$ lies in the darker triangle
$\{\lambda\le\lambda(0,\beta)\}$.

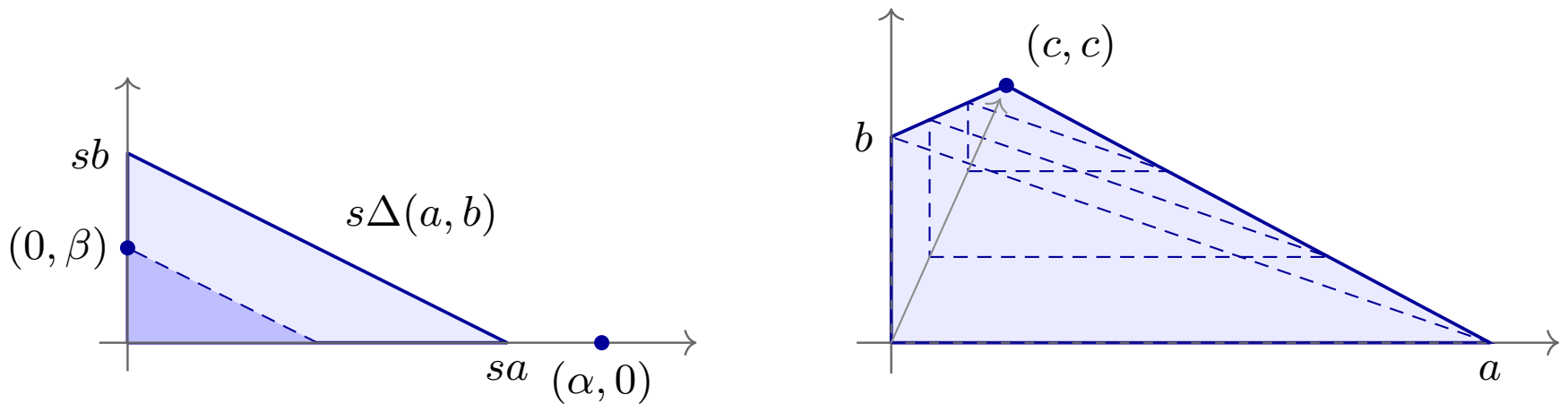
\begin{center}
\begin{tikzpicture}[font=\footnotesize,x=.7cm,y=.7cm,baseline=0pt]
  \draw[reshape region] (0,0)--(4,0)--(0,2)--cycle;
  \fill[blue!25] (0,0)--(2,0)--(0,1)--cycle;
  \draw[blue!60!black,densely dashed] (2,0)--(0,1);
  \draw[reshape axis] (-.3,0)--(6,0);
  \draw[reshape axis] (0,-.3)--(0,2.8);
  \fill[lattice] (0,1) circle (1.6pt);
  \fill[lattice] (5,0) circle (1.6pt);
  \node[left] at (0,1) {$(0,\beta)$};
  \node[below] at (5,0) {$(\alpha,0)$};
  \node[below] at (4,0) {$sa$};
  \node[left] at (0,2) {$sb$};
  \node at (3.1,1.35) {$s\Delta(a,b)$};
\end{tikzpicture}
\hspace{2em}
\begin{tikzpicture}[font=\footnotesize,x=.85cm,y=1.9cm,baseline=0pt]
  \draw[reshape region] (0,0)--(5.2,0)--(1,1)--(0,.8)--cycle;
  \draw[reshape axis] (-.3,0)--(5.8,0);
  \draw[reshape axis] (0,-.12)--(0,1.3);
  \foreach \t in {0,0.3333,0.6667}
    \draw[blue!60!black,densely dashed]
      (\t,\t)--({\t+(1-\t)*5.2},\t)--(\t,{\t+(1-\t)*0.8})--cycle;
  \draw[->,black!45] (0,0)--(.95,.95);
  \fill[lattice] (1,1) circle (1.6pt);
  \node[above right] at (1,1) {$(c,c)$};
  \node[below] at (5.2,0) {$a$};
  \node[left] at (0,.8) {$b$};
\end{tikzpicture}
\end{center}

\emph{Putting things together.} We obtain
$\nu(f\circ\Phi^{-1})\in(j,j)+s\Delta(a,b)$. Since
$(j,j)=\frac jc\,(c,c)$ and $\frac jc+s=\kappa$, the points of this triangle
are convex combinations, rescaled by $\kappa$, of the point $(c,c)$ and of
points of $\Delta(a,b)$; hence they lie in $\kappa Q$. The right picture
shows, for $\kappa=1$, the triangles $t\,(c,c)+(1-t)\Delta(a,b)$ with
$t=0,\frac13,\frac23$: as $t=j/c$ grows they shrink and slide along the
diagonal towards the vertex $(c,c)$, and together they fill $Q$.
\end{proof}

For $n>2$, the nodal move acts on the first two coordinates, the others
being labels, as in Lemma~\ref{lem:valuation-move}.

\begin{example}\label{ex:nodal-move}
Let $n=2$ and $S=\Delta(3,2)\cap\Z^2$, so that $\M(S)$ is spanned by $1$,
$x_1$, $x_1^2$, $x_1^3$, $x_2$, $x_1x_2$ and $x_2^2$, and consider the basis
\[
\begin{gathered}
 f_0=1,\quad f_1=x_1,\quad f_2=x_1+x_2,\quad f_3=x_1^2+2x_1+2x_2,\\
 f_4=x_1^3+2x_1^2+2x_1x_2,\quad
 f_5=x_1^3+8x_1^2+4x_1x_2+8x_1+8x_2,\quad g.
\end{gathered}
\]
We compute the nodal move $T_{\Phi,\nu}(S)$ for two choices of weights. Since
\[
 f_k\circ\psi=(v+1)^k(v-1)^{e_k},
 \qquad\text{with $e_0=0$, $e_4=2$ and $e_k=1$ otherwise},
\]
the pure powers of $\xi$ and $\eta$ in the expansion of $f_k\circ\Phi^{-1}$
start with $\xi^k$ and $\eta^{e_k}$, while the other monomials have weight at
least $1/a+1/b$. Hence $\nu(f_k\circ\Phi^{-1})$ is the $\lambda$-smaller of
$(k,0)$ and $(0,e_k)$, as long as its weight is less than $1/a+1/b$.
Moreover $\nu(g\circ\Phi^{-1})=(1,1)$, because $g=\xi\eta$.

For $(a,b)=(26/5,4/5)$, the variables $\xi$ and $\eta$ have weights $5/26$
and $5/4$, and $1/a+1/b=75/52$. Since $\lambda(k,0)\le25/26<5/4$ for
$k\le5$, every $f_k$ has valuation $(k,0)$, and
\[
 T_{\Phi,\nu}(S)=\{(0,0),(1,0),\ldots,(5,0),(1,1)\}.
\]
For $(a,b)=(24/5,6/5)$, the weights are $5/24$ and $5/6$, and
$1/a+1/b=25/24$. Now $\lambda(k,0)<\lambda(0,1)=5/6$ for $k\le3$ and
$\lambda(4,0)=5/6<\lambda(0,2)$, but $\lambda(0,1)<\lambda(5,0)=25/24$. Thus
$f_0,\ldots,f_4$ keep their valuations, while that of $f_5$ becomes
$(0,1)$:
\[
 T_{\Phi,\nu}(S)=\{(0,0),(1,0),\ldots,(4,0),(0,1),(1,1)\}.
\]
In both cases the seven valuations are distinct, so they form all of
$T_{\Phi,\nu}(S)$ by Lemma~\ref{lem:degeneration}(i).

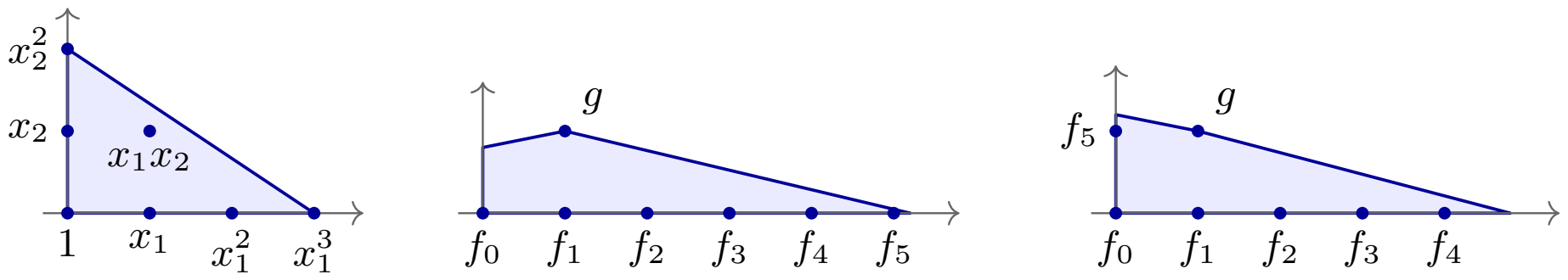
\begin{center}
\begin{tikzpicture}[font=\footnotesize,x=.64cm,y=.64cm,baseline=0pt]
  \draw[reshape region] (0,0)--(3,0)--(0,2)--cycle;
  \draw[reshape axis] (-.3,0)--(3.6,0);
  \draw[reshape axis] (0,0)--(0,2.5);
  \foreach \p in {(0,0),(1,0),(2,0),(3,0),(0,1),(1,1),(0,2)}
    \fill[lattice] \p circle (1.4pt);
  \node[below] at (0,0) {$1$};
  \node[below] at (1,0) {$x_1$};
  \node[below] at (2,0) {$x_1^2$};
  \node[below] at (3,0) {$x_1^3$};
  \node[left] at (0,1) {$x_2$};
  \node[below] at (1,1) {$x_1x_2$};
  \node[left] at (0,2) {$x_2^2$};
\end{tikzpicture}
\hspace{1em}
\begin{tikzpicture}[font=\footnotesize,x=.64cm,y=.64cm,baseline=0pt]
  \draw[reshape region] (0,0)--(5.2,0)--(1,1)--(0,.8)--cycle;
  \draw[reshape axis] (-.3,0)--(5.8,0);
  \draw[reshape axis] (0,0)--(0,1.6);
  \foreach \i in {0,...,5} {
    \fill[lattice] (\i,0) circle (1.4pt);
    \node[below] at (\i,0) {$f_\i$};
  }
  \fill[lattice] (1,1) circle (1.4pt);
  \node[above right] at (1,1) {$g$};
\end{tikzpicture}
\hspace{1em}
\begin{tikzpicture}[font=\footnotesize,x=.64cm,y=.64cm,baseline=0pt]
  \draw[reshape region] (0,0)--(4.8,0)--(1,1)--(0,1.2)--cycle;
  \draw[reshape axis] (-.3,0)--(5.4,0);
  \draw[reshape axis] (0,0)--(0,1.8);
  \foreach \i in {0,...,4} {
    \fill[lattice] (\i,0) circle (1.4pt);
    \node[below] at (\i,0) {$f_\i$};
  }
  \fill[lattice] (0,1) circle (1.4pt);
  \node[left] at (0,1) {$f_5$};
  \fill[lattice] (1,1) circle (1.4pt);
  \node[above right] at (1,1) {$g$};
\end{tikzpicture}
\end{center}

On the left is $S$, each point labelled by its monomial. In the middle and
on the right is $T_{\Phi,\nu}(S)$ for the two weights, each point labelled
by the basis element with that valuation. The shaded regions are
$\Delta(3,2)$ and the quadrilateral $Q$ with vertices $(0,0)$, $(a,0)$,
$(1,1)$ and $(0,b)$: in both cases $T_{\Phi,\nu}(S)$ consists of the lattice
points of $Q$. The inclusion is
Proposition~\ref{prop:nodal-move} with $\ell_1=3$, $\ell_2=2$, $c=1$ and
$\kappa=1$. The first weight is the one used in the proof of
Proposition~\ref{prop:reshape} for $w=5/6$; the second has $b>c$, which that
proof does not use, and every $b\le1$ (with $a=6-b$) gives the first set. In
both cases the shape changes while the number of points does not, and by
(M3) $\M(S)$ separates $m$-jets at $N$ points of $(\C^*)^2$ whenever
$\M(T_{\Phi,\nu}(S))$ does.
\end{example}

\subsubsection*{Compressions}
Compressions are the simplest moves of the second kind: they act on one
coordinate at a time, and they are computed by elementary means.

\begin{definition}\label{def:compression}
Let $K\subset\R^n$ be a compact convex set and $1\le i\le n$. The
\emph{compression} $\mathcal C_i(K)$ is obtained by sliding each chord of $K$
parallel to the $i$-th axis until it starts at $u_i=0$.
\end{definition}

For $1\le i\le n$, let $\nu_i$ be the order of vanishing along $x_i=1$,
and let $T_{\nu_i}$ be the corresponding move of
Lemma~\ref{lem:valuation-move}: it acts on the $i$-th coordinate, with the
other coordinates as labels, and is given by $\Omega=\C^*$, $\Lambda'=\Z$
(so negative exponents are allowed), $o=1$, $\Phi(x_i)=x_i-1$ and the usual
order on $\Z_{\ge0}$.

\begin{lemma}\label{lem:compression}
Let $1\le i\le n$.
\begin{enumerate}[label=(\alph*),leftmargin=*]
 \item On each lattice line parallel to the $i$-th axis, $T_{\nu_i}$ replaces
 the $d$ points of a finite set $S\subset\Z^n$ on that line by the points
 with $i$-th coordinate $0,\ldots,d-1$.
 \item For every finite $A\subset\Z^n$, every compact convex $K\subset\R^n$
 and every $\kappa\ge0$,
 \[
  A\subset\kappa K
  \quad\Longrightarrow\quad
  T_{\nu_i}(A)\subset\kappa\,\mathcal C_i(K).
 \]
\end{enumerate}
\end{lemma}

\begin{proof}
(a) Let $a_1,\ldots,a_d$ be the $i$-th coordinates of the points on such a
line. The move replaces them by the orders of vanishing at $1$ of the
nonzero elements of $\langle x^{a_1},\ldots,x^{a_d}\rangle$, which are $d$
distinct integers by Lemma~\ref{lem:degeneration}(i). They are all smaller
than $d$, because the derivatives of order $<d$ at $1$ form a nonsingular
matrix: the $l$-th derivative of $x^a$ at $1$ is $a(a-1)\cdots(a-l+1)$, a
monic polynomial of degree $l$ in $a$, so the determinant is the Vandermonde
determinant $\prod_{j<k}(a_k-a_j)\ne0$.
Hence the orders are $0,\ldots,d-1$.

(b) A chord containing $d$ lattice points has length at least $d-1$. Now
apply (a) and $\mathcal C_i(\kappa K)=\kappa\,\mathcal C_i(K)$.
\end{proof}

The picture shows $T_{\nu_2}$ on a set $S$ of nine points in a
quadrilateral $K$. Each vertical line is treated separately: its $d$
points are replaced by the points with second coordinate $0,\ldots,d-1$. On the line $u_1=2$, for instance, the
exponents $3,4,5$ become $0,1,2$: these are the orders of vanishing at
$x_2=1$ of $x_2^3$, $x_2^3(x_2-1)$ and $x_2^3(x_2-1)^2$, which span the same
space as $x_2^3$, $x_2^4$, $x_2^5$. The thick segments show the corresponding
chords of $K$ and of $\mathcal C_2(K)$, as in part~(b).
Filled dots represent the points of $S$ and
$T_{\nu_2}(S)$, respectively, while hollow dots
represent the remaining lattice points of the
corresponding polygons.

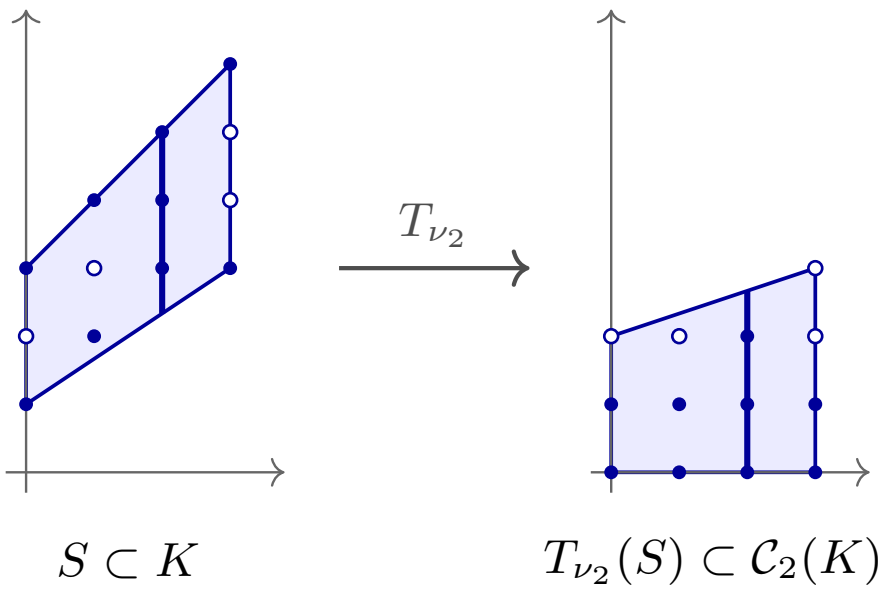
\begin{center}
\begin{tikzpicture}[font=\footnotesize,x=.45cm,y=.45cm]
  \draw[reshape region] (0,1)--(3,3)--(3,6)--(0,3)--cycle;
  \draw[reshape axis] (-.3,0)--(3.8,0);
  \draw[reshape axis] (0,-.3)--(0,6.8);
  \draw[reshape chord] (2,{7/3})--(2,5);
  \foreach \p in {(0,1),(0,3),(1,2),(1,4),(2,3),(2,4),(2,5),(3,3),(3,6)}
    \fill[lattice] \p circle (1.3pt);
    
\foreach \p in {(0,2),(1,3),(3,4),(3,5)}
  \filldraw[lattice free] \p circle (1.3pt);

  \node at (1.5,-1.3) {$S\subset K$};
  \draw[->,thick,black!70] (4.6,3)--node[above]{$T_{\nu_2}$}(7.4,3);
  \begin{scope}[shift={(8.6,0)}]
    \draw[reshape region] (0,0)--(3,0)--(3,3)--(0,2)--cycle;
    \draw[reshape axis] (-.3,0)--(3.8,0);
    \draw[reshape axis] (0,-.3)--(0,6.8);
    \draw[reshape chord] (2,0)--(2,{8/3});
    \foreach \p in {(0,0),(0,1),(1,0),(1,1),(2,0),(2,1),(2,2),(3,0),(3,1)}
      \fill[lattice] \p circle (1.3pt);

\foreach \p in {(0,2),(1,2),(3,2),(3,3)}
  \filldraw[lattice free] \p circle (1.3pt);

    \node at (1.5,-1.3) {$T_{\nu_2}(S)\subset\mathcal C_2(K)$};
  \end{scope}
\end{tikzpicture}
\end{center}

\subsubsection*{Reshaping a pair of intercepts}
We can now change the shape of a simplex. The next proposition replaces two
intercepts $\ell_1,\ell_2$ by $w$ and $\ell_1\ell_2/w$, which have the same
product, for every $w$ smaller than $c=\min\{\ell_1/3,\ell_2/2\}$; the bound
on $w$ comes from the nodal move. Figure~\ref{fig:reshape} shows the six
moves of the proof in an explicit example.

\begin{proposition}\label{prop:reshape}
Let $\ell_1,\ldots,\ell_n>0$ and $0<w<c:=\min\{\ell_1/3,\ell_2/2\}$. There
exists a move $T$ on $\Z^n_{\ge0}$, with values in $\Z^n_{\ge0}$, such that,
for every finite $S\subset\Z^n_{\ge0}$ and every $\kappa\ge0$,
\[
 S\subset\kappa\Delta(\ell_1,\ldots,\ell_n)
 \quad\Longrightarrow\quad
 T(S)\subset\kappa\Delta(w,\ell_1\ell_2/w,\ell_3,\ldots,\ell_n).
\]
\end{proposition}

\begin{proof}
We first let $n=2$. Put $\Theta=\ell_1\ell_2$ and $\mu=\Theta/w-\Theta/c>0$, let $h$ be the
integer with $\mu<hc\le\mu+c$, and set $b=hc-\mu$ and $a=\Theta/c-b$. Then
\[
 0<b\le c,\qquad a+b=\Theta/c,\qquad a+hc=\Theta/w,\qquad hc-b=\mu>0,
\]
and $a\ge5c>0$, since $\Theta\ge6c^2$. Each of the six moves below sends sets in
$\kappa K$ into $\kappa K'$, for every $\kappa\ge0$, where $K$ and $K'$ are
the regions before and after it in Figure~\ref{fig:reshape}, starting from
$K=\Delta(\ell_1,\ell_2)$; all these regions have area $\Theta/2$. Only the nodal
move is not elementary: it creates the vertex $(c,c)$ and the real
parameter $b$, which lets $w$ take any value in $(0,c)$.

\smallskip\noindent\textbf{(1) Nodal move.} Since $a+b=\Theta/c$,
Proposition~\ref{prop:nodal-move} shows that the nodal move $T_{\Phi,\nu}$
with weights $(a,b)$ sends sets in $\kappa\Delta(\ell_1,\ell_2)$ into
$\kappa Q$, where
\[
 Q=\operatorname{conv}\{(0,0),(a,0),(c,c),(0,b)\}.
\]

\smallskip\noindent\textbf{(2) Shear.} The unimodular map
$\sigma(u_1,u_2)=(u_1-u_2,u_2)$ gives
\[
 \sigma(Q)=\operatorname{conv}\{(0,0),(a,0),(0,c),(-b,b)\}.
\]

\smallskip\noindent\textbf{(3) Vertical compression.} Since $b\le c$, the
vertical chord of $\sigma(Q)$ over $u_1=t$ has length $c(1+t/b)$ for
$-b\le t\le0$, and $c(1-t/a)$ for $0\le t\le a$. Hence
\[
 B:=\mathcal C_2(\sigma(Q))=\operatorname{conv}\{(-b,0),(a,0),(0,c)\},
\]
and $T_{\nu_2}$ sends sets in $\kappa\sigma(Q)$ into $\kappa B$ by
Lemma~\ref{lem:compression}(b).

\smallskip\noindent\textbf{(4) Unimodular map.} The map
$\rho(u_1,u_2)=(u_2,hu_2-u_1)$ gives
\[
 R:=\rho(B)=\operatorname{conv}\{(0,-a),(0,b),(c,hc)\}.
\]

\smallskip\noindent\textbf{(5) Horizontal compression.} The horizontal chord
of $R$ at height $t$ has length $c(t+a)/(a+hc)$ for $-a\le t\le b$, and,
since $hc>b$, it decreases linearly to $0$ for $b\le t\le hc$. Its maximum,
at $t=b$, is $c(a+b)/(a+hc)=w$. Hence
\[
 \mathcal C_1(R)=\operatorname{conv}\{(0,-a),(0,hc),(w,b)\},
\]
and the move is $T_{\nu_1}$.

\smallskip\noindent\textbf{(6) Vertical compression.} The vertical chord of
$\mathcal C_1(R)$ over $u_1=t\in[0,w]$ has length
$(a+hc)(1-t/w)=(\Theta/w)(1-t/w)$. Hence
$\mathcal C_2(\mathcal C_1(R))=\Delta(w,\Theta/w)$, and the move is $T_{\nu_2}$.

\begin{figure}[H]
\centering
\tikzset{
  reshape region/.style={draw=blue!60!black,fill=blue!8,
    line width=.7pt,line join=round},
  reshape axis/.style={draw=black!60,line width=.45pt,->},
  reshape chord/.style={draw=blue!60!black,line width=1.15pt},
  lattice/.style={fill=blue!60!black},
  lattice free/.style={fill=white,draw=blue!60!black,line width=.5pt}
}
\begin{tabular}{@{}c@{\hspace{.8em}}c@{\hspace{.8em}}c@{\hspace{.8em}}c@{}}
\begin{tikzpicture}[font=\footnotesize,x=.35cm,y=1.1cm,baseline=0pt]
  \draw[reshape region] (0,0)--(3,0)--(0,2)--cycle;
  \draw[reshape axis] (-.25,0)--(3.7,0);
  \draw[reshape axis] (0,-.12)--(0,2.35);
  \foreach \p in {(0,0),(1,0),(2,0),(3,0),(0,1),(1,1),(0,2)}
    \fill[lattice] \p circle (1.2pt);
  \node[below] at (3,0) {$3$};
  \node[left] at (0,2) {$2$};
  \node[below left] at (0,0) {$0$};
\end{tikzpicture}
&
\begin{tikzpicture}[font=\footnotesize,x=.35cm,y=1.1cm,baseline=0pt]
  \draw[reshape region] (0,0)--(5.2,0)--(1,1)--(0,.8)--cycle;
  \draw[reshape axis] (-.25,0)--(5.9,0);
  \draw[reshape axis] (0,-.12)--(0,1.35);
  \foreach \p in {(0,0),(1,0),(2,0),(3,0),(4,0),(5,0),(1,1)}
    \fill[lattice] \p circle (1.2pt);
  \node[below] at (5.2,0) {$26/5$};
  \node[left] at (0,.8) {$4/5$};
  \node[above right] at (1,1) {$(1,1)$};
  \node[below left] at (0,0) {$0$};
\end{tikzpicture}
&
\begin{tikzpicture}[font=\footnotesize,x=.35cm,y=1.1cm,baseline=0pt]
  \draw[reshape region] (0,0)--(5.2,0)--(0,1)--(-.8,.8)--cycle;
  \draw[reshape axis] (-1.2,0)--(5.9,0);
  \draw[reshape axis] (0,-.12)--(0,1.35);
  \draw[reshape chord] (-.4,.4)--(-.4,.9);
  \foreach \p in {(0,0),(1,0),(2,0),(3,0),(4,0),(5,0),(0,1)}
    \fill[lattice] \p circle (1.2pt);
  \node[below] at (5.2,0) {$26/5$};
  \node[above right] at (0,1) {$1$};
  \node[above left] at (-.8,.8) {$(-4/5,4/5)$};
\end{tikzpicture}
&
\begin{tikzpicture}[font=\footnotesize,x=.35cm,y=1.1cm,baseline=0pt]
  \draw[reshape region] (-.8,0)--(5.2,0)--(0,1)--cycle;
  \draw[reshape axis] (-1.2,0)--(5.9,0);
  \draw[reshape axis] (0,-.12)--(0,1.35);
  \draw[reshape chord] (-.4,0)--(-.4,.5);
  \foreach \p in {(0,0),(1,0),(2,0),(3,0),(4,0),(5,0),(0,1)}
    \fill[lattice] \p circle (1.2pt);
  \node[below] at (-.8,0) {$-4/5$};
  \node[below] at (5.2,0) {$26/5$};
  \node[above right] at (0,1) {$1$};
\end{tikzpicture}
\\
(0) $\Delta(3,2)$ & (1) $Q$ & (2) $\sigma(Q)$ & (3) $B=\mathcal C_2(\sigma(Q))$
\end{tabular}

\medskip
\begin{tabular}{@{}c@{\hspace{2em}}c@{\hspace{2em}}c@{}}
\begin{tikzpicture}[font=\footnotesize,x=1.8cm,y=.27cm,baseline=-1.404cm]
  \draw[reshape region] (0,-5.2)--(0,.8)--(1,2)--cycle;
  \draw[reshape axis] (0,-5.6)--(0,2.8);
  \draw[reshape axis] (-.1,0)--(1.3,0);
  \draw[reshape chord] (0,.8)--({5/6},.8);
  \foreach \p in {(0,-5),(0,-4),(0,-3),(0,-2),(0,-1),(0,0),(1,2)}
    \fill[lattice] \p circle (1.2pt);
  \node[left] at (0,-5.2) {$-26/5$};
  \node[left] at (0,.8) {$4/5$};
  \node[above right] at (1,2) {$(1,2)$};
\end{tikzpicture}
&
\begin{tikzpicture}[font=\footnotesize,x=1.8cm,y=.27cm,baseline=-1.404cm]
  \draw[reshape region] (0,-5.2)--({5/6},.8)--(0,2)--cycle;
  \draw[reshape axis] (0,-5.6)--(0,2.8);
  \draw[reshape axis] (-.1,0)--(1.3,0);
  \draw[reshape chord] (0,.8)--({5/6},.8);
  \foreach \p in {(0,-5),(0,-4),(0,-3),(0,-2),(0,-1),(0,0),(0,2)}
    \fill[lattice] \p circle (1.2pt);
  \filldraw[lattice free] (0,1) circle (1.2pt);
  \node[left] at (0,-5.2) {$-26/5$};
  \node[left] at (0,2) {$2$};
  \node[above right] at ({5/6},.8) {$(5/6,4/5)$};
\end{tikzpicture}
&
\begin{tikzpicture}[font=\footnotesize,x=1.8cm,y=.27cm,baseline=0pt]
  \draw[reshape region] (0,0)--({5/6},0)--(0,7.2)--cycle;
  \draw[reshape axis] (0,-.3)--(0,8);
  \draw[reshape axis] (-.1,0)--(1.3,0);
  \foreach \j in {0,...,6}
    \fill[lattice] (0,\j) circle (1.2pt);
  \filldraw[lattice free] (0,7) circle (1.2pt);
  \node[below] at ({5/6},0) {$5/6$};
  \node[left] at (0,7.2) {$36/5$};
  \node[below left] at (0,0) {$0$};
\end{tikzpicture}
\\
(4) $R=\rho(B)$ & (5) $\mathcal C_1(R)$ & (6) $\Delta(5/6,36/5)$
\end{tabular}
\caption{The regions in the proof of Proposition~\ref{prop:reshape} for
$\ell_1=3$, $\ell_2=2$ and $w=5/6$. Then $c=1$, $\Theta=6$, $\mu=6/5$, $h=2$,
$b=4/5$, $a=26/5$ and $\Theta/w=36/5$; every region has area $\Theta/2=3$. The dots
are the lattice points: the filled ones are the images of the seven lattice
points of $\Delta(3,2)$, the hollow ones are not attained. The scales differ
between the axes and between the two rows. The thick segments show a chord
before and after a compression.}
\label{fig:reshape}
\end{figure}
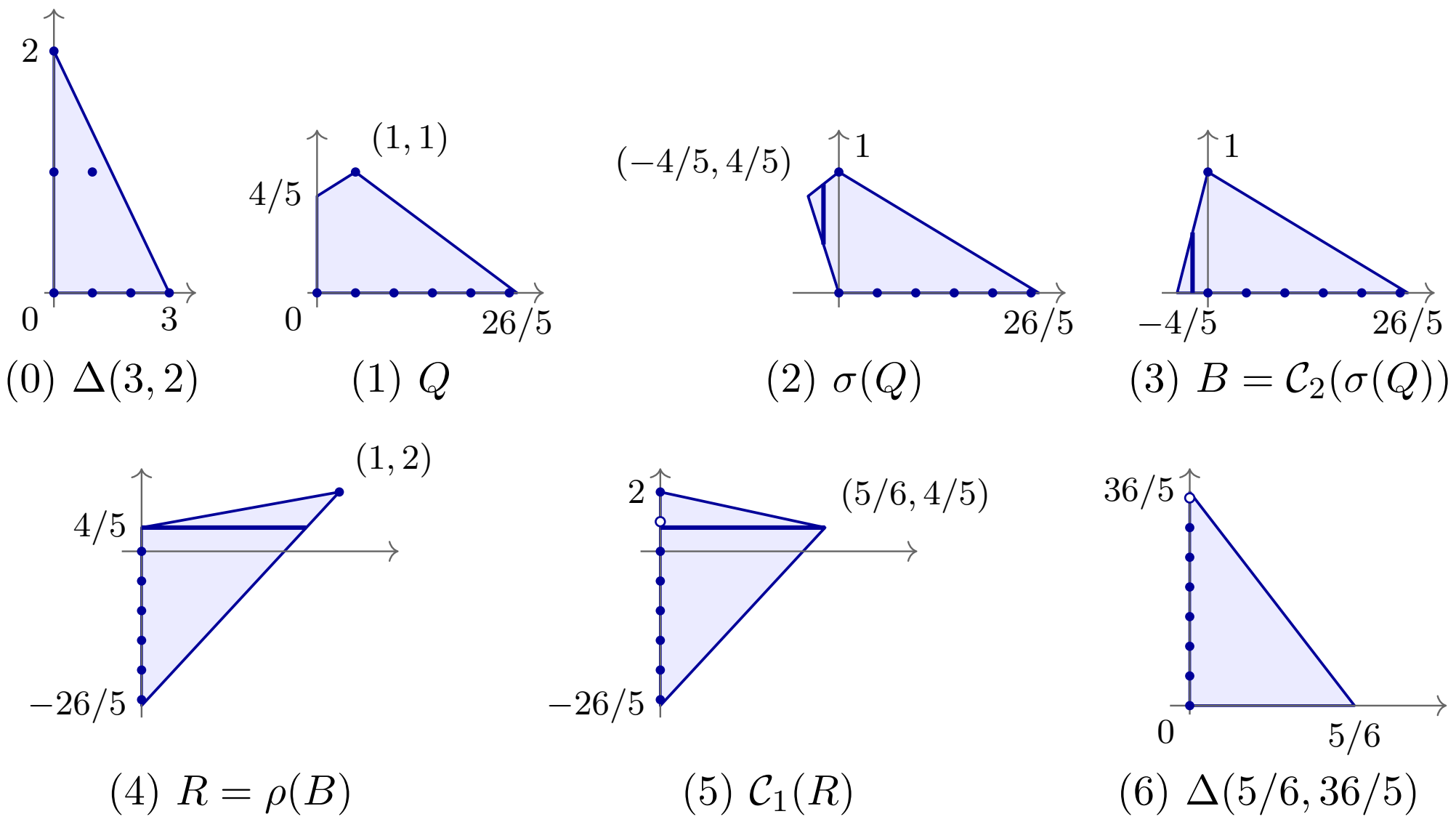

By Lemmas~\ref{lem:unimodular}, \ref{lem:valuation-move}
and~\ref{lem:compression}, the composition
\[
 T=T_{\nu_2}\circ T_{\nu_1}\circ\rho\circ T_{\nu_2}\circ\sigma\circ T_{\Phi,\nu}
\]
is a move, and $T(S)\subset\kappa\Delta(w,\Theta/w)$ whenever
$S\subset\kappa\Delta(\ell_1,\ell_2)$. Its values lie in $\Z^2_{\ge0}$,
since every finite $S\subset\Z^2_{\ge0}$ lies in some
$\kappa\Delta(\ell_1,\ell_2)$.
For $n>2$, apply the same moves to the first two coordinates, carrying the
remaining ones as labels; they act separately on each slice. If
$S\subset\kappa\Delta(\ell_1,\ldots,\ell_n)$, every nonempty slice satisfies
$S^\gamma\subset\kappa_\gamma\Delta(\ell_1,\ell_2)$, where
$\kappa_\gamma=\kappa-\sum_{i\ge3}\gamma_i/\ell_i\ge0$, so its image lies in
$\kappa_\gamma\Delta(w,\Theta/w)$. This is the assertion.
\end{proof}

\subsubsection*{From $P_0$ to $P$}
Recall that $P_0=\Delta(1/q,\ldots,1/q,q^{n-1}L^n)$ and
$P=\Delta(w,\ldots,w,rw)$; since $rw^n=L^n$, both simplices have volume
$L^n/n!$. Recall also that $C=2q$, except when $q=L^n=1$, in which case
$C=3$. To pass from $P_0$ to $P$ we apply Proposition~\ref{prop:reshape}
$n-1$ times: each application trades a short intercept $1/q$ for $w$ and
stretches the long intercept by the factor $1/(qw)$, so that the volume does
not change.

\begin{lemma}\label{lem:iterated-reshape}
Assume $w<1/C$.
There is a move $T$ on $\Z^n_{\ge0}$, with values in $\Z^n_{\ge0}$, such that
\[
 S\subset\kappa P_0
 \quad\Longrightarrow\quad
 T(S)\subset\kappa P
\]
for every finite $S\subset\Z^n_{\ge0}$ and every $\kappa\ge0$.
\end{lemma}

\begin{proof}
Up to a permutation of the coordinates,
$P_0=\Delta(q^{n-1}L^n,1/q,\ldots,1/q)$. Apply Proposition~\ref{prop:reshape}
$n-1$ times, each time to the current long intercept $A$ (initially
$q^{n-1}L^n$) and one of the intercepts $1/q$, permuting coordinates as
needed. Each application replaces $(A,1/q)$ by $(w,A/(qw))$. Since
$qw<1/2$ (as $C\ge2q$), the long intercept increases, so it is never smaller
than $q^{n-1}L^n$. At each step, the hypothesis of Proposition~\ref{prop:reshape}
is satisfied, since
\[
 w\max\{3/A,2q\}
 \le w\max\bigl\{3/(q^{n-1}L^n),2q\bigr\}
 =wC<1,
\]
where the maximum on the right is $2q$ if $q^nL^n\ge2$, and $3$ if
$q=L^n=1$. At the end, the first $n-1$ intercepts equal $w$, and the last
one is $q^{n-1}L^n/(qw)^{n-1}=L^n/w^{n-1}=rw$. Composing these moves and
permutations gives $T$.
\end{proof}

\subsection{Step 3: interpolation}\label{subsec:step3}

After Step~2 we have additive sets $F_k\subset kP$ with
$h^0(Y,kL)\sim\vol(P)k^n$ elements, that is, asymptotically as many as the
lattice points of $kP$. Such sets cannot have holes far from the boundary:
they contain all the lattice points of $kK$, for every compact $K$ in the
interior of $P$ and $k\gg0$ (Lemma~\ref{lem:saturation}). We then exhibit an
explicit set $J_{r,m}$ of exponents, shaped like $P$, whose monomials
separate $m$-jets at $r$ points (Lemma~\ref{lem:hermite}). For
$m=\lfloor k\theta\rfloor$ a translate of it fits into $kK$, and we obtain
\eqref{eq:star}.

Let $T$ be the move of
Lemma~\ref{lem:iterated-reshape} and $F_k=T(S_k)$. By
Lemma~\ref{lem:flag}, properties (M1)--(M2), and asymptotic
Riemann--Roch, the sequence $(F_k)$ is additive, $F_k\subset kP\cap\Z^n$,
and
\[
 \#F_k=h^0(Y,kL)=\frac{L^n}{n!}k^n+O(k^{n-1})=\vol(P)k^n+O(k^{n-1}).
\]
\begin{lemma}\label{lem:saturation}
Let $P\subset\R^n$ be compact and convex with nonempty interior, and let
$(F_k)$ be an additive sequence such that
\[
 F_k\subset kP\cap\Z^n,
 \qquad
 \#F_k=\vol(P)k^n+o(k^n).
\]
Then for every compact $K\subset\interior P$ we have $kK\cap\Z^n\subset F_k$
for all $k\gg0$.
\end{lemma}

\begin{proof}
The idea is that a point of $kK$ can be written in many ways as the sum of a
point of $k_1P$ and a point of $k_2P$, with $k_1+k_2=k$, while $F_{k_1}$ and
$F_{k_2}$ miss only few lattice points; so one of these decompositions uses
points of $F_{k_1}$ and $F_{k_2}$, and additivity does the rest.

In detail, since $\#(kP\cap\Z^n)=\vol(P)k^n+o(k^n)$, only $o(k^n)$ lattice
points of $kP$ are missing from $F_k$. Choose $\delta>0$ with
$K+\bar B(0,\delta)\subset P$, and write $k=k_1+k_2$ with
$k_1=\lfloor k/2\rfloor\le k_2$. Let $u\in kK\cap\Z^n$. Every lattice point
$v$ with $|v-\frac{k_1}ku|\le\delta k_1$ satisfies $v\in k_1P$ and
$u-v\in k_2P$. There are at least a fixed positive multiple of $k^n$ such
$v$, uniformly in $u$, and only $o(k^n)$ of them have $v\notin F_{k_1}$ or
$u-v\notin F_{k_2}$. Hence, for $k$ large, some $v$ gives
$u=v+(u-v)\in F_{k_1}+F_{k_2}\subset F_k$.
\end{proof}

For $m\ge0$, define
\[
 J_{r,m}
 =\left\{(\beta,j)\in\Z_{\ge0}^{n-1}\times\Z_{\ge0}:
          |\beta|+\frac jr<m+1\right\},
\]
that is, $J_{r,m}$ consists of the lattice points of
$\Delta(m+1,\ldots,m+1,r(m+1))$, excluding the facet opposite the origin.
Since $P=\Delta(w,\ldots,w,rw)$,
\begin{equation}\label{eq:J-in-P}
 J_{r,m}\subset\frac{m+1}{w}P,
 \qquad
 \#J_{r,m}
 =r\sum_{|\beta|\le m}(m+1-|\beta|)
 =r\binom{m+n}{n}.
\end{equation}
The set $J_{r,m}$ is a union of columns: over each
$\beta\in\Z^{n-1}_{\ge0}$ with $|\beta|\le m$ it contains the
$r(m+1-|\beta|)$ points $(\beta,j)$ with $0\le j<r(m+1-|\beta|)$. The
picture shows $J_{3,2}$ for $n=2$, inside $\frac{m+1}{w}P=\Delta(3,9)$: its
columns have $9$, $6$ and $3$ points.

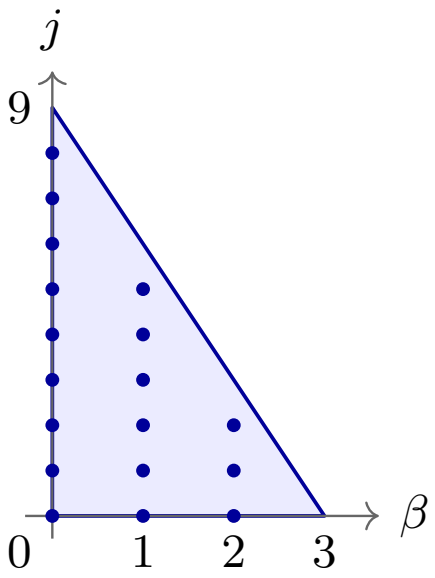
\begin{center}
\begin{tikzpicture}[font=\footnotesize,x=.6cm,y=.3cm]
  \draw[reshape region] (0,0)--(3,0)--(0,9)--cycle;
  \draw[reshape axis] (-.3,0)--(3.6,0) node[right] {$\beta$};
  \draw[reshape axis] (0,-.5)--(0,9.8) node[above] {$j$};
  \foreach \j in {0,...,8} \fill[lattice] (0,\j) circle (1.3pt);
  \foreach \j in {0,...,5} \fill[lattice] (1,\j) circle (1.3pt);
  \foreach \j in {0,...,2} \fill[lattice] (2,\j) circle (1.3pt);
  \node[below] at (1,0) {$1$};
  \node[below] at (2,0) {$2$};
  \node[below] at (3,0) {$3$};
  \node[left] at (0,9) {$9$};
  \node[below left] at (0,0) {$0$};
\end{tikzpicture}
\end{center}

Each column is designed for interpolation in the last variable: a polynomial
in $x_n$ of degree less than $r(m+1-|\beta|)$ can take any prescribed Taylor
coefficients of order at most $m-|\beta|$ at $r$ given points, and these are
the coefficients that multiply $y^\beta=\prod_{i<n}(x_i-1)^{\beta_i}$ in an
$m$-jet. For $J_{3,2}$ these are the Taylor coefficients of order at most
$2$, $1$ and $0$ at three points, that is, $9$, $6$ and $3$ conditions.

\begin{lemma}\label{lem:hermite}
Let $t_1,\ldots,t_r\in\C^*$ be distinct. Then $\M(J_{r,m})$ separates
$m$-jets at the points $(1,\ldots,1,t_j)$, $1\le j\le r$.
\end{lemma}

\begin{proof}
Put $y=(x_1-1,\ldots,x_{n-1}-1)$.
We look for a polynomial of the form
\[
 f=\sum_{|\beta|\le m}y^\beta f_\beta(x_n)
\]
with prescribed $m$-jets at the given points.
In the local coordinates $(y,x_n-t_j)$, the
$m$-jet of $f$ is determined by the Taylor
coefficients of each $f_\beta$ at $t_j$
through degree $m-|\beta|$.
Thus, for each fixed $\beta$, we need to prescribe
$d:=m+1-|\beta|$ coefficients at each of the $r$
points $t_j$.
Since the $t_j$ are distinct, by the
Chinese remainder theorem, polynomials of degree less than $rd$ map
isomorphically onto $\bigoplus_{j=1}^r\C[t]/(t-t_j)^d$.
Hence we can choose $f_\beta$ of degree less than
$rd=r(m+1-|\beta|)$ with any prescribed Taylor
coefficients through degree $m-|\beta|$ at all
the $t_j$.
Doing this for every $\beta$, we obtain a polynomial
$f$ with the required $m$-jets.
Moreover, expanding $y^\beta$ in the original
variables produces only monomials
$x_1^{\alpha_1}\cdots x_{n-1}^{\alpha_{n-1}}$
with $|\alpha|\le|\beta|$.
Since every exponent $\ell$ occurring in $f_\beta$
satisfies $\ell<r(m+1-|\beta|)$, we have
\[
 |\alpha|+\frac{\ell}{r}
 \le|\beta|+\frac{\ell}{r}<m+1.
\]
Thus $f\in\M(J_{r,m})$, as required.
\end{proof}

\begin{lemma}\label{lem:jets-in-F}
If $w<1/C$ and $0<\theta<w$, then for $k\gg0$ the space $H^0(Y,kL)$
separates $\lfloor k\theta\rfloor$-jets at $r$ distinct points of $Y$.
\end{lemma}

\begin{proof}
Put $m=\lfloor k\theta\rfloor$. Since $\theta/w<1$, some translate
$v+(\theta/w)P$ lies in $\interior P$; let $K\subset\interior P$ be a compact
neighbourhood of it, and $u_k=\lfloor kv\rfloor$, componentwise. Since
$u_k/k\to v$ and $(m+1)/(kw)\to\theta/w$, \eqref{eq:J-in-P} gives
$u_k+J_{r,m}\subset kK$ for $k$ large, and Lemma~\ref{lem:saturation} gives
$u_k+J_{r,m}\subset F_k$. 
By Lemma~\ref{lem:hermite}, $\M(J_{r,m})$
separates $m$-jets at $r$ points of the torus.
Since multiplication by the torus unit $x^{u_k}$
preserves jet separation, the same holds for
\[
 \M(u_k+J_{r,m})\subset\M(F_k),
\]
and hence for $\M(F_k)$. By (M3) so does
$\M(S_k)$, and by Lemma~\ref{lem:flag}(c) the space $H^0(Y,kL)$ separates
$m$-jets at $r$ distinct points of $Y$.
\end{proof}

\subsection{Step 4: from jets to Seshadri constants}\label{subsec:step4}

Finally, jet separation bounds the Seshadri constant from below. If
$H^0(Y,kL)$ separates $m$-jets at the points, then for every curve $\Gamma$
through one of them there is a section of $kL$ that vanishes to order at
least $m$ at all the points but not identically on $\Gamma$; intersecting
it with $\Gamma$ gives $kL\cdot\Gamma\ge m\sum_i\mult_{p_i}\Gamma$
(Lemma~\ref{lem:curves}). Jet separation is an open condition on the
configuration of points, and using countably many values of $k$ and $m$
leads to very general points.

\begin{lemma}\label{lem:curves}
If $H^0(Y,kL)$ separates $m$-jets at distinct points $p_1,\ldots,p_r$, with
$m\ge1$, then $kL\cdot\Gamma\ge m\sum_i\mult_{p_i}\Gamma$ for every integral
curve $\Gamma\subset Y$.
\end{lemma}

\begin{proof}
We may assume that $\Gamma$ contains one of the points, say $p_{i_0}$. 
Since $\Gamma$ is an integral curve, its local
maximal ideal is not nilpotent. Thus Nakayama's
lemma gives
$\m_{\Gamma,p_{i_0}}^m\ne
\m_{\Gamma,p_{i_0}}^{m+1}$.
Since the quotient
$\m_{\Gamma,p_{i_0}}^m/
\m_{\Gamma,p_{i_0}}^{m+1}$
is generated by the images of monomials of degree
$m$ in local coordinates at $p_{i_0}$, one of
these monomials has nonzero image. By jet
separation, some $s\in H^0(Y,kL)$ has this $m$-jet at $p_{i_0}$ and zero
$m$-jet at the other points. 
Thus $s$ vanishes to order $m$ at $p_{i_0}$
and to order at least $m+1$ at the other
points, while its restriction to $\Gamma$
is nonzero.
Therefore, the local intersection multiplicity
of $\operatorname{div}(s)$ and $\Gamma$ at $p_i$ is at least
$m\mult_{p_i}\Gamma$ for every $i$, and
\[
 kL\cdot\Gamma=\deg(s|_\Gamma)\ge m\sum_i\mult_{p_i}\Gamma . \qedhere
\]
\end{proof}

\begin{proof}[Proof of Theorem~\ref{thm:maximality}]
Recall that $w=(L^n/r)^{1/n}$. The inequality
$\eps(L;p_1,\ldots,p_r)\le w$ follows from
\eqref{eq:volume}. For the reverse inequality,
fix numbers $0<\theta_j<w$ converging to $w$.
For given
$k$ and $m$, the configurations in $U_r(Y)$ at which $H^0(Y,kL)$ separates
$m$-jets form a Zariski-open subset, which is dense if nonempty, since
$U_r(Y)$ is irreducible. By Lemma~\ref{lem:jets-in-F}, for each $j$ there is
$k_j\ge1/\theta_j$ such that this subset is nonempty for
$m=\lfloor k\theta_j\rfloor$ and all $k\ge k_j$. Take $(p_1,\ldots,p_r)$ in
the intersection of these countably many dense open subsets; this is a very
general configuration. For every integral curve $\Gamma$ through some $p_i$,
Lemma~\ref{lem:curves} gives
\[
 \frac{L\cdot\Gamma}{\sum_i\mult_{p_i}\Gamma}
 \ge\frac{\lfloor k\theta_j\rfloor}{k}
 \qquad\text{for all $j$ and all $k\ge k_j$.}
\]
Letting $k\to\infty$ and then $j\to\infty$, we obtain
$\eps(L;p_1,\ldots,p_r)\ge w$.
\end{proof}

\section{Non-polyhedral nef cones}\label{sec:main}

In this section we prove Theorem~\ref{thm:main}. Let $L$ be an ample line
bundle on $Y$, let $\pi\colon X\to Y$ be the blow-up of $r$ distinct
points, with exceptional divisors $E_1,\ldots,E_r$, and put
\[
 w=\Bigl(\frac{L^n}{r}\Bigr)^{1/n},
 \qquad
 D=\pi^*L-w\sum_{i=1}^rE_i ,
\]
with $w$ as in Section~\ref{sec:preliminaries}. If
the points are very general and $r>C^nL^n$, then $D$ is nef by
Theorem~\ref{thm:maximality}. Since $D^n=L^n-rw^n=0$, it lies on the
boundary of $\Nef(X)$. On the other hand, if the powers
$w,\ldots,w^{n-1}$ are irrational, $D$ is positive on every
proper subvariety of $X$. We show that these two properties force the
boundary of $\Nef(X)$ to be curved near $D$, so that $\Nef(X)$ cannot be
polyhedral. The argument is general (Proposition~\ref{prop:criterion}); we
then check its hypotheses for blow-ups of points
(Corollary~\ref{cor:blowup}), and finally choose $r$ so that $w$ has
the required irrationality (Lemma~\ref{lem:arithmetic}).

\subsection{A criterion for non-polyhedrality}\label{subsec:criterion}

Let $D$ be a nef class on a smooth projective variety $X$ of dimension
$n$, with $D^n=0$, which is positive on every proper subvariety. Adding a
nef class to $D$ preserves positivity on proper subvarieties, and by the
Nakai--Moishezon criterion a nef class with this property fails to be
ample only if its top self-intersection vanishes. Thus, if $\Nef(X)$ were
polyhedral, every class $D+B$, with $B$ in a facet $F$ through $D$, would
have zero top self-intersection. Expanding $(D+B)^n$, this forces the
quadratic form
\[
 Q_D(A,B)=D^{n-2}\cdot A\cdot B\qquad\text{on }N^1(X)_\R
\]
to vanish on $F$, and hence on the hyperplane spanned by $F$. This is
impossible if $Q_D$ has rank at least three.

The picture shows the situation schematically for a surface with
$\rho(X)=3$, where $Q_D$ is the intersection form. Both halves represent
the same affine slice of $N^1(X)_\R$: the circle is the slice of the cone
$\{Q_D(B,B)=0\}$, and the nef cone lies in the disc bounded by it,
touching the circle at $D$. On the left, $\Nef(X)$ is drawn as if it were
polyhedral. Then $D$ lies on an edge $F$ (thick), whose other points, such
as $B$, lie inside the disc, so that $Q_D(B,B)>0$; the proof below shows
that they should instead lie on the circle, which contains no segment. On
the right, the boundary of the nef cone is curved near $D$, and $D$ is
exposed by the tangent line $\{D^{n-1}\cdot B=0\}$
(Remark~\ref{rem:exposed}).

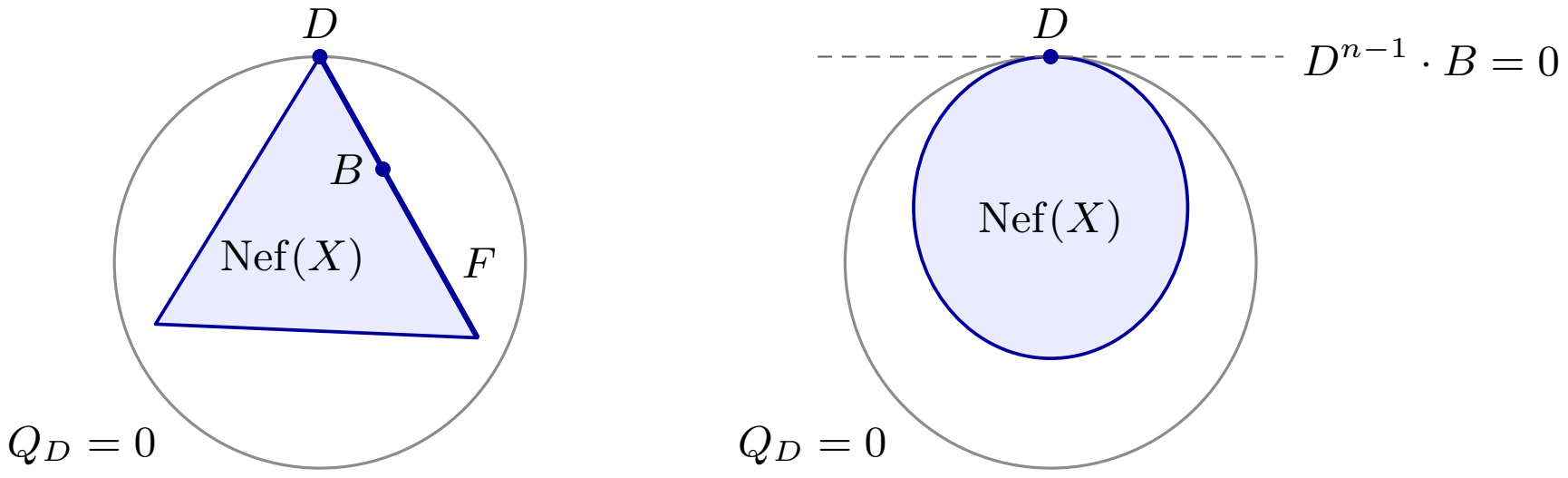
\begin{center}
\begin{tikzpicture}[font=\footnotesize,x=1cm,y=1cm,baseline=0pt]
  \draw[black!45,line width=.6pt] (0,0) circle (1.5);
  \draw[reshape region] (0,1.5)--(1.15,-.55)--(-1.2,-.45)--cycle;
  \draw[reshape chord] (0,1.5)--(1.15,-.55);
  \fill[lattice] (0,1.5) circle (1.6pt);
  \fill[lattice] (.46,.68) circle (1.6pt);
  \node[above] at (0,1.5) {$D$};
  \node[left] at (.46,.68) {$B$};
  \node[right] at (.9,0) {$F$};
  \node at (-.2,.02) {$\Nef(X)$};
  \node[below left] at (-1.06,-1.06) {$Q_D=0$};
\end{tikzpicture}
\hspace{3em}
\begin{tikzpicture}[font=\footnotesize,x=1cm,y=1cm,baseline=0pt]
  \draw[black!45,line width=.6pt] (0,0) circle (1.5);
  \draw[reshape region] (0,.4) ellipse (1 and 1.1);
  \draw[black!60,densely dashed] (-1.7,1.5)--(1.7,1.5);
  \fill[lattice] (0,1.5) circle (1.6pt);
  \node[above] at (0,1.5) {$D$};
  \node[right] at (1.7,1.5) {$D^{n-1}\cdot B=0$};
  \node at (0,.3) {$\Nef(X)$};
  \node[below left] at (-1.06,-1.06) {$Q_D=0$};
\end{tikzpicture}
\end{center}

\begin{proposition}\label{prop:criterion}
Let $X$ be a smooth projective variety of dimension $n\ge2$, and let
$D\in\Nef(X)$ satisfy $D^n=0$ and $D^{\dim Z}\cdot Z>0$ for every integral
subvariety $Z\subsetneq X$ of positive dimension. If the symmetric
bilinear form $Q_D$ has rank at least three, then $\Nef(X)$ is not
polyhedral.
\end{proposition}

\begin{proof}
Suppose that $\Nef(X)$ is polyhedral. Since $D^n=0$, the class $D$ is not
ample, so it lies in a facet $F$ of $\Nef(X)$. Let $B\in F$. Then
$D+B\in F$ is not ample either, while
\[
 (D+B)^{\dim Z}\cdot Z\ge D^{\dim Z}\cdot Z>0
\]
for every integral subvariety $Z\subsetneq X$ of positive dimension, since
$D$ and $B$ are nef. By the Nakai--Moishezon criterion for real classes
\cite[Theorem~2.3.18]{Laz04}, \cite[Theorem~1.4]{FM}, this forces
$(D+B)^n=0$. All terms of the binomial expansion of $(D+B)^n$ are
nonnegative, so they all vanish; in particular $\binom n2Q_D(B,B)=0$.

Thus $Q_D(B,B)=0$ for every $B\in F$. Since $F$ is a convex cone, applying
this to $B$, $B'$ and $B+B'$ gives $Q_D(B,B')=0$ for all $B,B'\in F$, and
since $F$ spans a hyperplane $W$, the form $Q_D$ vanishes on $W\times W$.
In a basis of $W$ completed by one vector, the matrix of $Q_D$ is zero
outside the last row and the last column, so it has rank at most two.
\end{proof}

\subsection{Blow-ups of points}\label{subsec:blowups}

We now check the hypotheses of Proposition~\ref{prop:criterion} for the
class $D$ introduced at the beginning of this section. The key point is
positivity on subvarieties. Let $W\subset Y$ be a subvariety of dimension
$k$ through some of the points, and let $Z$ be its strict transform. Then
\[
 D^k\cdot Z=d-w^k\mu,
 \qquad\text{where}\qquad
 d=L^k\cdot W,\quad \mu=\sum_i\mult_{p_i}W
\]
are positive integers. Nefness of $D$ gives $d\ge w^k\mu$, and the
irrationality of $w^k$ makes the inequality strict. The picture shows
the plane with coordinates $(d,\mu)$. Since $D$ is nef, the pair
$(d,\mu)$ is a lattice point of the shaded region $\{d\ge w^k\mu\}$
(filled dots), while the hollow dots are excluded. The boundary line has
irrational slope, so it meets no lattice point other than the origin.

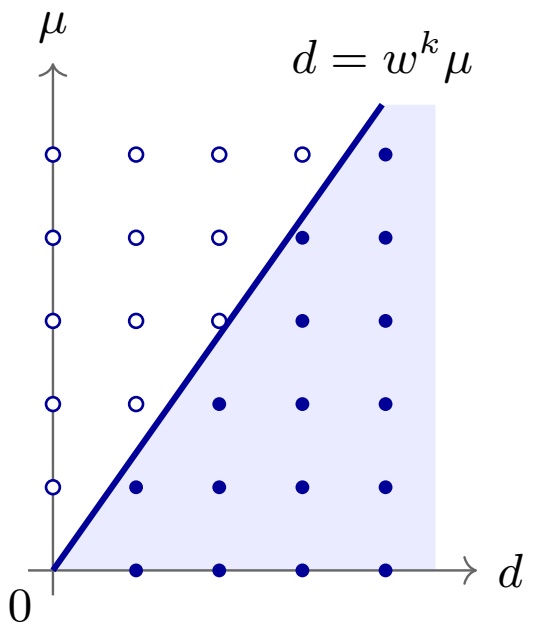
\begin{center}
\begin{tikzpicture}[font=\footnotesize,x=.55cm,y=.55cm]
  \fill[blue!8] (0,0)--(4.6,0)--(4.6,5.6)--({5.6/1.4142},5.6)--cycle;
  \draw[reshape axis] (-.3,0)--(5.1,0) node[right] {$d$};
  \draw[reshape axis] (0,-.3)--(0,6.1) node[above] {$\mu$};
  \draw[reshape chord] (0,0)--({5.6/1.4142},5.6)
    node[above] {$d=w^k\mu$};
  \foreach \p in {(1,0),(1,1),(2,0),(2,1),(2,2),(3,0),(3,1),(3,2),(3,3),
                  (3,4),(4,0),(4,1),(4,2),(4,3),(4,4),(4,5)}
    \fill[lattice] \p circle (1.3pt);
  \foreach \p in {(0,1),(0,2),(0,3),(0,4),(0,5),(1,2),(1,3),(1,4),(1,5),
                  (2,3),(2,4),(2,5),(3,5)}
    \filldraw[lattice free] \p circle (1.3pt);
  \node[below left] at (0,0) {$0$};
\end{tikzpicture}
\end{center}

\begin{corollary}\label{cor:blowup}
Let $L$ be an ample line bundle on a smooth projective variety $Y$ of
dimension $n\ge2$, let $\pi\colon X\to Y$ be the blow-up of $r\ge2$
distinct points, and put
\[
 w=(L^n/r)^{1/n},\qquad D=\pi^*L-w\sum_{i=1}^rE_i.
\]
If $D$ is nef and $w^k\notin\Q$ for $1\le k<n$, then $\Nef(X)$ is not
polyhedral.
\end{corollary}

\begin{proof}
Clearly $D^n=L^n-rw^n=0$. Let $Z\subsetneq X$ be an integral
subvariety of dimension $k\ge1$.
If $Z\subset E_i$, then
$D^k\cdot Z>0$, since $D|_{E_i}=w\,\mathcal O_{\PP^{n-1}}(1)$ is ample
on $E_i\cong\PP^{n-1}$.
Otherwise $Z$ is the strict transform of
$W=\pi(Z)$, and
\begin{equation}\label{eq:subvariety}
 D^k\cdot Z=L^k\cdot W-w^k\sum_{i=1}^r\mult_{p_i}W,
\end{equation}
since $E_i^k\cdot Z=(-1)^{k-1}\mult_{p_i}W$, the degree of the
projectivized tangent cone of $W$ at $p_i$ up to sign, and the mixed terms
vanish. The right-hand side is nonnegative because $D$ is nef. If some
$\mult_{p_i}W$ is positive, it is nonzero because $w^k$ is irrational,
while $L^k\cdot W$ and $\sum_i\mult_{p_i}W$ are integers; otherwise it
equals $L^k\cdot W>0$.

If $A=\pi^*A_0-\sum_ia_iE_i$ and
$B=\pi^*B_0-\sum_ib_iE_i$, then
\begin{equation}\label{eq:hodge-form}
 Q_D(A,B)=L^{n-2}\cdot A_0\cdot B_0-w^{n-2}\sum_ia_ib_i .
\end{equation}
By the Hodge index theorem, this form is nondegenerate of signature
$(1,\rho(X)-1)$, where $\rho(X)=\rho(Y)+r\ge3$. Hence
Proposition~\ref{prop:criterion} applies.
\end{proof}

As in the right half of the first picture, $D$ spans an exposed extremal
ray of $\Nef(X)$, in the sense recalled in the introduction, cut out by the
hyperplane tangent to the cone $\{Q_D(B,B)=0\}$ along $D$.

\begin{remark}\label{rem:exposed}
In the situation of Corollary~\ref{cor:blowup},
\[
 \Nef(X)\cap\{B:D^{n-1}\cdot B=0\}=\R_{\ge0}D .
\]
Indeed, $D^{n-1}\cdot B=Q_D(D,B)$. The Lorentzian form
\eqref{eq:hodge-form} is negative semidefinite on the orthogonal of the
isotropic vector $D$, with kernel $\R D$, while every nef class $B$
satisfies $Q_D(B,B)\ge0$.
\end{remark}

\subsection{Proof of Theorem~\ref{thm:main}}\label{subsec:proof-main}

It remains to choose the number of points. The irrationality required by
Corollary~\ref{cor:blowup} holds for the smallest number of points allowed
by Theorem~\ref{thm:maximality}, by the following elementary lemma.
Larger numbers of points are then handled by Lemma~\ref{lem:more-points}:
blowing up further points cannot make cones of cycles polyhedral, because
every subvariety is the image of its strict transform.

\begin{lemma}\label{lem:arithmetic}
Let $n\ge2$, let $c,v$ be positive integers, and put $r=c^nv+1$ and
$\alpha=(v/r)^{1/n}$. Then $\alpha^k\notin\Q$ for $1\le k<n$.
\end{lemma}

\begin{proof}
If $\alpha^k\in\Q$, then $\alpha^g\in\Q$ for $g=\gcd(n,k)$, since also
$\alpha^n\in\Q$. Put $e=n/g$, so that $e>1$. As $(\alpha^g)^e=v/r$ and
$\gcd(v,r)=1$, we get $v=s^e$ and $r=t^e$ with $s,t\in\Z_{>0}$. Then
$t^e=(c^gs)^e+1$, so two positive $e$-th powers differ by one, which is
impossible.
\end{proof}

\begin{lemma}\label{lem:more-points}
Let $f\colon X'\to X$ be the blow-up of a smooth projective variety $X$ of
dimension $n$ at finitely many points. For every $1\le k<n$, if
$\Eff_k(X)$ is not polyhedral, then neither is
$\Eff_k(X')$. In particular, if $\Nef(X)$ is not
polyhedral, then neither are $\Nef(X')$ and $\NE(X')$.
\end{lemma}

\begin{proof}
Suppose that $\Eff_k(X')$ is polyhedral. Then so
is its image under $f_*$, which is therefore closed and contained in
$\Eff_k(X)$. Every integral $k$-dimensional
subvariety of $X$ is the image of its strict transform in $X'$, so this
image contains all effective $k$-cycle classes on $X$, and hence their
closure. Thus
\[
 f_*\Eff_k(X')=\Eff_k(X)
\]
would be polyhedral, a contradiction. For the last assertion, take $k=1$
and use the duality between the cone of curves and the nef cone.
\end{proof}

\begin{proof}[Proof of Theorem~\ref{thm:main}]
Choose $L$ ample and $q\ge1$ with $qL$ very ample, let $C$ be as in
Theorem~\ref{thm:maximality}, and set
\begin{equation}\label{eq:threshold}
 r_0=C^nL^n+1 .
\end{equation}
Let $\pi\colon X\to Y$ be the blow-up at $r_0$ very general points, and
let $w$ and $D$ be as at the beginning of this section, with $r=r_0$.
By Theorem~\ref{thm:maximality}, $D$ is nef, and by
Lemma~\ref{lem:arithmetic}, with $c=C$ and $v=L^n$, the powers
$w^k=(L^n/r_0)^{k/n}$ with $1\le k<n$ are irrational.
Corollary~\ref{cor:blowup} shows that $\Nef(X)$ is not polyhedral, and
Lemma~\ref{lem:more-points} extends this to every $r>r_0$. The cone of
curves is not polyhedral either, since it is dual to $\Nef(X)$ and a
closed convex cone is polyhedral if and only if its dual is.

For the explicit values, let $L$ be the hyperplane bundle of the given
embedding and $q=1$. If $\delta=L^n\ge2$, then $C=2$ and
$r_0=2^n\delta+1$. If $Y=\PP^n$, take $L=\mathcal O_{\PP^n}(1)$, so that
$C=3$ and $r_0=3^n+1$.
\end{proof}

\subsection{Explicit bounds}\label{sec:examples}

The value $r_0=C^nL^n+1$ in \eqref{eq:threshold} is sufficient for
Theorem~\ref{thm:main}, but it is not optimal. We now make it explicit in
some examples and compare it with the \emph{sharp threshold}, the least
number of very general points for which the nef cone of the blow-up is
not polyhedral, whenever the latter is known; by
Lemma~\ref{lem:more-points}, the nef cone then remains non-polyhedral for
every larger number of points. As in the proof of Theorem~\ref{thm:main},
if $H$ is very ample with $\delta=H^n$, taking $L=H$ and $q=1$ gives
\begin{equation}\label{eq:degree-bound}
 r_0=\begin{cases}
 2^n\delta+1,&\delta\ge2,\\
 3^n+1,&\delta=1,
 \end{cases}
\end{equation}
and writing $H=qL$ with $q\ge2$ does not improve this value, since
$(2q)^nL^n=2^nH^n$. The case $\delta=1$ is that of $Y=\PP^n$ with
$H=\mathcal O_{\PP^n}(1)$.

For $\PP^n$ we thus get $r_0=3^n+1$, for instance $28$ for $\PP^3$ and
$82$ for $\PP^4$. On the other hand, for $2\le r\le2^n$ the cone of curves
of the blow-up of $\PP^n$ at $r$ very general points is generated by the
exceptional lines and the secant lines \cite[Proposition~4.1]{CLO16}, so
it is rational polyhedral. Hence the sharp threshold for $\PP^n$ lies
between $2^n+1$ and $3^n+1$, and for $\PP^3$ it equals $2^3+1=9$ by
Theorem~\ref{thm:sharp-threefolds}.

The same formula is easily evaluated for other polarized varieties. A
smooth complete intersection of multidegree $(d_1,\ldots,d_s)$ has
$\delta=d_1\cdots d_s$, so $r_0=2^n\delta+1$ when $\delta\ge2$; for
instance, $r_0=2^{n+1}+1$ for a smooth quadric. For a product
$Y=Y_1\times\cdots\times Y_s$ of polarized varieties $(Y_i,H_i)$ of
dimensions $n_i$, with $H$ the exterior product of the $H_i$, one has
\[
 H^n=\frac{n!}{n_1!\cdots n_s!}\prod_iH_i^{n_i},
\]
and in particular $\delta=n!/(n_1!\cdots n_s!)$ for
$\PP^{n_1}\times\cdots\times\PP^{n_s}$ with $\mathcal O(1,\ldots,1)$. The
table collects the resulting values for some threefolds, together with
the sharp thresholds given by Theorem~\ref{thm:sharp-threefolds}.

\begin{center}
\begin{tabular}{@{}lrrr@{}}
\toprule
$Y$ (with the indicated embedding) & $H^3$ & sufficient $r_0$
 & sharp threshold\\
\midrule
$\PP^3$ & $1$ & $28$ & $9$\\
smooth quadric in $\PP^4$ & $2$ & $17$ & --\\
$\PP^1\times\PP^2$, Segre & $3$ & $25$ & --\\
smooth quintic in $\PP^4$ & $5$ & $41$ & --\\
$(\PP^1)^3$, Segre & $6$ & $49$ & $7$\\
\bottomrule
\end{tabular}
\end{center}

In dimension two the sharp thresholds are classical. For $\PP^2$,
\eqref{eq:degree-bound} gives $r_0=10$, and indeed the class
$H-\frac1{\sqrt{10}}\sum_{i=1}^{10}E_i$ is nef by
Theorem~\ref{thm:maximality}, or by Nagata's conjecture
\cite{OAI26a,Tev26}. The sharp threshold, however, is $9$: the blow-up of
$\PP^2$ at nine very general points has infinitely many $(-1)$-curves
\cite{Nag60}, each spanning an extremal ray of the cone of curves, whereas
for at most eight points the blow-up is a del Pezzo surface, whose cone of
curves is rational polyhedral. Similarly, for $\PP^1\times\PP^1$ with
$\mathcal O(1,1)$, \eqref{eq:degree-bound} gives $r_0=9$, while the sharp
threshold is $8$. This follows from the plane case: blowing up a point of
$\PP^1\times\PP^1$ and contracting the strict transforms of the two
rulings through it gives $\PP^2$, so that the blow-up of
$\PP^1\times\PP^1$ at $r$ very general points is the blow-up of $\PP^2$ at
$r+1$ very general points. We record the precise statement, which is also
used in Section~\ref{sec:nine-points}.

\begin{remark}\label{rem:quadric-marking}
Let $T$ be the blow-up of $\PP^1\times\PP^1$ at $r\ge1$ very general
points, with ruling classes $f_1,f_2$ and exceptional classes
$g_1,\ldots,g_r$. Contracting the strict transforms of the two rulings
through the first point identifies $T$ with the blow-up of $\PP^2$ at
$r+1$ points, with marking
\[
 h=f_1+f_2-g_1,\qquad e_0=f_1-g_1,\qquad e_1=f_2-g_1,\qquad
 e_j=g_j\ (2\le j\le r).
\]
The inverse construction blows up two points of the plane and contracts
the line through them. These constructions give dominant correspondences
between the configuration spaces, so very general configurations
correspond to very general ones.
\end{remark}

\section{Sharp thresholds in dimension three}\label{sec:nine-points}

In this section we prove Theorem~\ref{thm:sharp-threefolds}. The
polyhedral ranges are known \cite[Proposition~4.1]{CLO16},
\cite[Theorem~3.7]{BU26}, and by Lemma~\ref{lem:more-points} it suffices
to find a non-exposed extremal ray in $\NE(X_9^3)$ and in $\NE(Y_7^3)$.
In both cases the points lie on a unique surface, a quadric for $X_9^3$
and a surface of multidegree $(1,1,1)$ for $Y_7^3$, whose strict
transform $S$ is the blow-up of $\PP^2$ at ten very general points and
satisfies $S|_S=-K_S$. Up to curves of $S$, the cone of curves of the
threefold is generated by finitely many classes on which $S$ vanishes:
secant lines through two of the points in the first case, ruling fibres
through one of them in the second. On $S$ we use an irrational nef class $R$ of square zero, which
comes from the Seshadri constants of \cite{LU26}
(Lemma~\ref{lem:lu-plane-class}). It is the restriction of a nef class
$A$ on the threefold, and its push-forward spans the required ray
(Lemma~\ref{lem:non-exposed}).

\subsection{An irrational class on the plane blown up at ten points}

The irrational input is the following. By \cite{LU26}, on the blow-up of
$\PP^2$ at nine very general points there is an ample class whose
Seshadri constant at a further very general point is $2\sqrt5$. Blowing up
this point produces a nef class of square zero, positive on every curve,
on the blow-up of $\PP^2$ at ten very general points. Five quadratic
transformations bring it into the form $R$ below, which is adapted to the
embedding of $S$ in $X_9^3$.

\begin{lemma}\label{lem:lu-plane-class}
Let $S$ be the blow-up of $\PP^2$ at ten very general points, with marking
$h,e_0,\ldots,e_9$, and let $s=\sqrt5$. The class
\begin{equation}\label{eq:lu-plane-class}
 R=(8s-2)h-(2s+2)(e_0+e_1)-(3s-2)\sum_{i=2}^{5}e_i-2s\sum_{i=6}^{9}e_i
\end{equation}
is nef, positive on every integral curve, and satisfies $R^2=0$ and
$K_S\cdot R=2$.
\end{lemma}

\begin{proof}
By \cite{LU26}, on the blow-up $S'$ of $\PP^2$ at nine very general points,
the class $L=9h-3(e_1+\cdots+e_5)-2(e_6+\cdots+e_9)$ is ample with
$\eps(L;x)=2s$ at a very general point $x$. So on the blow-up of $S'$ at
$x$, with exceptional class $e_0$, the class $D_0=L-2se_0$ is nef with
$D_0^2=0$. It is positive on every integral curve: $D_0\cdot e_0=2s$, and
for the strict transform of a curve $C\subset S'$ we get
$L\cdot C-2s\mult_xC$, which is positive by ampleness if $\mult_xC=0$,
and by nefness and irrationality otherwise.

Write classes as $(d;m_1,\ldots,m_{10})$ and apply five quadratic
transformations, each centred at the three largest multiplicities:
\[
\begin{aligned}
 (9;2s,3^5,2^4)
 &\mapsto(12-2s;3^4,2^4,(6-2s)^2)
 \mapsto(15-4s;3,2^4,(6-2s)^5)\\
 &\mapsto(23-8s;11-4s,2^2,(6-2s)^5,(10-4s)^2)\\
 &\mapsto(31-12s;(6-2s)^5,19-8s,(10-4s)^4)\\
 &\mapsto(44-18s;(6-2s)^2,(19-8s)^4,(10-4s)^4),
\end{aligned}
\]
where exponents denote repeated multiplicities. Multiplying the last class
by $2+s$ gives $R$. Quadratic transformations identify blow-ups of very
general configurations with blow-ups of very general configurations, and
preserve intersection numbers and $K_S$. Hence $R$ inherits the
properties of $D_0$, and $K_S\cdot R=2$ is a direct computation.
\end{proof}

\subsection{A criterion for a non-exposed ray}

Both sharp thresholds follow from Lemma~\ref{lem:non-exposed}, which
isolates the mechanism. Suppose that the cone of curves of a threefold
$X$ is generated by the curves of a surface $S$ together with finitely
many classes $c_j$, and that the restriction of a nef class $A$ to $S$ is a nef class $R$ with
$R^2=0$, positive on every curve of $S$. By the Hodge index theorem on
$S$, the cone $\iota_*\NE(S)$ is round at $\gamma=\iota_*R$, and $A$ is,
up to scaling, the only nef class vanishing on $\gamma$. If $A$ also
vanishes on some $c_j$, then the face of $\NE(X)$ cut out by $A$ is
spanned by $\gamma$ and such $c_j$. Thus $\gamma$ spans an extremal ray,
lying at the end of this face, but it is not exposed: its only supporting
hyperplane $A^\perp$ contains the $c_j$ as well. The condition
$S|_S=-K_S$, together with $K_S\cdot R>0$, makes $S$ negative on $\gamma$
and zero on the $c_j$, and this separates $\gamma$ from the $c_j$.

The picture shows an affine slice of $\NE(X)$ near $\gamma$. The face cut
out by $A$ is the segment from $\gamma$ to $c_j$ (thick). On the other
side of $\gamma$ the boundary comes from $\iota_*\NE(S)$ and is tangent to
the line $A^\perp$, so that every supporting line through $\gamma$ is
$A^\perp$ itself.

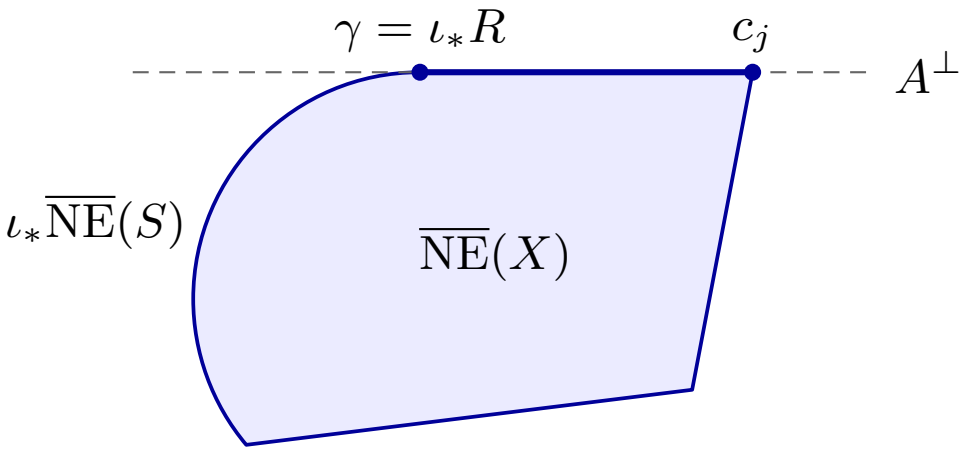
\begin{center}
\begin{tikzpicture}[font=\footnotesize,x=1cm,y=1cm]
  \draw[reshape region] (0,1.5) arc[start angle=90,end angle=220,radius=1.5]
    --(1.8,-.6)--(2.2,1.5)--cycle;
  \draw[black!60,densely dashed] (-1.9,1.5)--(3,1.5);
  \draw[reshape chord] (0,1.5)--(2.2,1.5);
  \fill[lattice] (0,1.5) circle (1.6pt);
  \fill[lattice] (2.2,1.5) circle (1.6pt);
  \node[above] at (0,1.5) {$\gamma=\iota_*R$};
  \node[above] at (2.2,1.5) {$c_j$};
  \node[right] at (3,1.5) {$A^\perp$};
  \node[left] at ({1.5*cos(160)},{1.5*sin(160)}) {$\iota_*\NE(S)$};
  \node at (.5,.3) {$\NE(X)$};
\end{tikzpicture}
\end{center}

\begin{lemma}\label{lem:non-exposed}
Let $X$ be a smooth projective threefold and $\iota\colon S\hookrightarrow
X$ a smooth surface with $S|_S=-K_S$. Let $A\in N^1(X)_\R$, put
$R=\iota^*A$, and let $c_1,\ldots,c_N$ be classes of integral curves on
$X$. Assume:
\begin{enumerate}
 \item[(a)] the restriction $\iota^*\colon N^1(X)_\R\to N^1(S)_\R$ is
 injective;
 \item[(b)] $S\cdot c_j=0$ for every $j$, and every integral curve
 $C\not\subset S$ has class in
 $\iota_*\NE(S)+\operatorname{Cone}(c_1,\ldots,c_N)$;
 \item[(c)] $R$ is nef and positive on every integral curve of $S$, with
 $R^2=0$ and $K_S\cdot R>0$, and $A\cdot c_j\ge0$ for all $j$, with
 equality for some $j$.
\end{enumerate}
Then $A$ is nef, and $\iota_*R$ spans an extremal ray of $\NE(X)$ that is
not exposed. In particular, $\NE(X)$ and $\Nef(X)$ are not polyhedral.
\end{lemma}

\begin{proof}
\emph{The cone of curves.} We have
$\NE(X)=\iota_*\NE(S)+\operatorname{Cone}(c_j)$. Indeed, by (b) the
right-hand side contains all curve classes. It is also closed:
$\iota_*\NE(S)$ is closed because $\iota^*B$ is ample for $B$ ample on
$X$, and two closed cones contained in the pointed cone $\NE(X)$ have
closed sum.

\emph{Nefness and the null face.} For $\beta\in\NE(S)$ we have
$A\cdot\iota_*\beta=R\cdot\beta\ge0$, so $A$ is nef by (c). Next we claim
that $\NE(S)\cap R^\perp=\R_{\ge0}R$. Let $\beta\in\NE(S)$ satisfy
$R\cdot\beta=0$, and let $\beta=P+N$ be its Zariski decomposition. Since
$R$ and $P$ are nef,
\[
 0=R\cdot\beta=R\cdot P+R\cdot N,
 \qquad R\cdot P\ge0,\quad R\cdot N\ge0,
\]
so $R\cdot P=R\cdot N=0$. As $R$ is positive on every integral curve of
$S$, we get $N=0$. The Hodge index theorem, together with
$R^2=R\cdot P=0$ and the nefness of $R$ and $P$, then gives $P=tR$ for
some $t\ge0$, proving the claim. By the description of $\NE(X)$ above and
the nefness of $A$, we obtain, with $\gamma=\iota_*R$,
\[
 \NE(X)\cap A^\perp
 =\operatorname{Cone}(\gamma,\ c_j:A\cdot c_j=0).
\]

\emph{Extremality.} Since $S|_S=-K_S$, we have
$S\cdot\gamma=-K_S\cdot R<0$ by (c), whereas $S\cdot c_j=0$ by (b).
Suppose that $\gamma=x+y$ with $x,y\in\NE(X)$. Since $A$ is nef and
$A\cdot\gamma=R^2=0$, both $x$ and $y$ lie in the face cut out by $A$, so
we can write
\[
 x=t\gamma+u,\qquad y=t'\gamma+v,
\]
where $t,t'\ge0$ and $u,v$ lie in the cone generated by the $c_j$ with
$A\cdot c_j=0$. Intersecting with $S$ gives $t+t'=1$. Hence $u+v=0$, and
since $\NE(X)$ is pointed, $u=v=0$.

\emph{Non-exposedness.} Let $B$ be a nef class with $B\cdot\gamma=0$. By
the projection formula, $(\iota^*B)\cdot R=B\cdot\gamma=0$. Since
$\iota^*B$ and $R$ are nef and $R^2=0$, the Hodge index theorem gives
$\iota^*B=tR$ for some $t\ge0$, and by (a) $B=tA$. By (c) there is an
index $j$ with $B\cdot c_j=0$, and $c_j$ is not proportional to $\gamma$,
since $S\cdot c_j=0\ne S\cdot\gamma$. Thus no nef class exposes the ray
$\R_{\ge0}\gamma$. Since every extremal ray of a polyhedral cone is
exposed, $\NE(X)$ is not polyhedral, and neither is its dual $\Nef(X)$.
\end{proof}

\subsection{Projective three-space}

For $X_9^3$, the surface $S$ is the strict transform of the quadric
through the nine points, and the classes $c_j$ are the strict transforms
of the secant lines: a line through two of the points meets the quadric
only at these two points, so $S$ vanishes on it.

\begin{proposition}\label{prop:nine-points}
The cones $\NE(X_r^3)$ and $\Nef(X_r^3)$ are polyhedral if and only if
$r\le8$. Moreover, $\NE(X_9^3)$ contains an extremal ray that is not
exposed.
\end{proposition}

\begin{proof}
Let $X=X_9^3$, with classes $H,E_i$; let $\ell$ be the class of a line,
$\epsilon_i$ that of a line in $E_i$, and
$\ell_{ij}=\ell-\epsilon_i-\epsilon_j$. Nine general points lie on a
unique quadric, which is smooth; let $\iota\colon S\hookrightarrow X$ be
its strict transform, the blow-up of $\PP^1\times\PP^1$ at the nine
points, with classes $f_1,f_2,g_1,\ldots,g_9$. By
Remark~\ref{rem:quadric-marking}, $S$ is the blow-up of $\PP^2$ at ten
very general points, since the incidence variety of smooth quadrics and
nine points on them is birational to $U_9(\PP^3)$. Since
$S\sim2H-\sum_iE_i$ and $K_X=-4H+2\sum_iE_i$, adjunction gives
$S|_S=-K_S$. We check the hypotheses of Lemma~\ref{lem:non-exposed}.

(a) The classes $\iota^*H=f_1+f_2$ and $\iota^*E_i=g_i$ are linearly
independent.

(b) Take the classes $\ell_{ij}$, for which $S\cdot\ell_{ij}=0$. Curves in
$E_i$ have class proportional to $\epsilon_i=\iota_*g_i$. Any other
integral curve $C\not\subset S$ has class
$[C]=d\ell-\sum_i m_i\epsilon_i$, with $d>0$, $0\le m_i\le d$, and
$\sum_i m_i\le2d$ since $S\cdot C\ge0$. Thus $[C]/d$ lies in the polytope
\[
 \Pi=\Bigl\{\ell-\sum_i u_i\epsilon_i:
       0\le u_i\le1,\ \sum_i u_i\le2\Bigr\},
\]
whose vertices are $\ell$, $\ell-\epsilon_i$, and $\ell_{ij}$. All of them
belong to $\operatorname{Cone}(\ell_{ij},\epsilon_i)$, hence so does
$[C]$.

(c) Let $s=\sqrt5$ and
\begin{equation}\label{eq:ambient-nef-class}
 A=(6s-4)H-(4s-6)E_1-(3s-2)\sum_{i=2}^{5}E_i-2s\sum_{i=6}^{9}E_i.
\end{equation}
In the marking of Remark~\ref{rem:quadric-marking}, $\iota^*A$ is the
class $R$ of Lemma~\ref{lem:lu-plane-class}. With $I=\{2,3,4,5\}$ and
$J=\{6,7,8,9\}$,
\[
\begin{array}{c|ccccc}
 \{i,j\} & i,j\in I & i\in I,\ j\in J & i,j\in J
                 & i=1,\ j\in I & i=1,\ j\in J\\ \hline
 A\cdot\ell_{ij} & 0 & s-2 & 2s-4 & 4-s & 2
\end{array}
\]
so all these values are nonnegative, and some of them vanish.

Lemma~\ref{lem:non-exposed} settles the case $r=9$, and
Lemma~\ref{lem:more-points} the case $r>9$. For $2\le r\le8$ the cone of
curves is generated by exceptional and secant lines
\cite[Proposition~4.1]{CLO16}, and for $r\le1$ the cones are clearly
polyhedral.
\end{proof}

\subsection{Products of three projective lines}

For $Y_7^3$ the argument is the same. The surface $S$ is now the strict
transform of the unique surface of multidegree $(1,1,1)$ through the
seven points, a del Pezzo surface of degree six, and the secant lines are
replaced by the strict transforms of the ruling fibres through one of the
points.

\begin{proposition}\label{prop:seven-product-points}
The cones $\NE(Y_r^3)$ and $\Nef(Y_r^3)$ are polyhedral if and only if
$r\le6$. Moreover, $\NE(Y_7^3)$ contains an extremal ray that is not
exposed.
\end{proposition}

\begin{proof}
Let $X=Y_7^3$, with ruling classes $H_1,H_2,H_3$, $H=H_1+H_2+H_3$, and
exceptional divisors $E_1,\ldots,E_7$; let $\ell_j$ be the class of a
fibre of the $j$-th factor and $\epsilon_i$ that of a line in $E_i$.
Seven general points lie on a unique surface
$S_0\in|\mathcal O(1,1,1)|$, which is smooth: on a fixed smooth member,
seven general points impose independent conditions on the
seven-dimensional space of restricted sections, so that member is the
only one through them. The surface $S_0$ is a del Pezzo surface of degree
six, and its three ruling pencils identify it with the blow-up of $\PP^2$
at three non-collinear points; conversely, the pencils of lines through
three such points embed this blow-up in $(\PP^1)^3$. Hence the strict
transform $\iota\colon S\hookrightarrow X$ is the blow-up of $\PP^2$ at
ten very general points, with marking
\begin{equation}\label{eq:product-plane-marking}
 \iota^*H_j=h-e_j\ (1\le j\le3),\qquad
 \iota^*E_i=e_{i+3}\ (1\le i\le7).
\end{equation}
Since $S\sim H-\sum_iE_i$ and $K_X=-2H+2\sum_iE_i$, we have $S|_S=-K_S$.
We check the hypotheses of Lemma~\ref{lem:non-exposed}.

(a) The classes $h-e_1,h-e_2,h-e_3,e_4,\ldots,e_{10}$ are linearly
independent.

(b) Take the classes $\ell_j-\epsilon_i$, for which
$S\cdot(\ell_j-\epsilon_i)=0$. Curves in $E_i$ have class proportional to
$\epsilon_i=\iota_*e_{i+3}$. Any other integral curve $C\not\subset S$
has class $\sum_jd_j\ell_j-\sum_im_i\epsilon_i$ with $d_j,m_i\ge0$, and
$S\cdot C\ge0$ gives $\sum_im_i\le d:=\sum_jd_j$. Choosing $b_i\ge m_i$
with $\sum_ib_i=d$, we get
\[
 [C]=\sum_{j,i}\frac{d_jb_i}{d}(\ell_j-\epsilon_i)
 +\sum_i(b_i-m_i)\epsilon_i .
\]

(c) Let $s=\sqrt5$. The quadratic transformation centred at the points
of multiplicities $2s+2$, $2s+2$ and $3s-2$ sends the class $R$ of
Lemma~\ref{lem:lu-plane-class}, after renumbering the exceptional
classes as $e_1,\ldots,e_{10}$, to
\begin{equation}\label{eq:product-surface-class}
 R'=(9s-6)h-(3s-2)\sum_{j=1}^{5}e_j
    -2s\sum_{j=6}^{9}e_j-(4s-6)e_{10},
\end{equation}
which has the same properties as $R$. By
\eqref{eq:product-plane-marking}, it is the restriction of
\begin{equation}\label{eq:product-ambient-class}
 A=(3s-2)(H-E_1-E_2)
   -2s\sum_{i=3}^{6}E_i-(4s-6)E_7.
\end{equation}
For every $j=1,2,3$ the intersection numbers are
\[
\begin{array}{c|ccc}
 i & i=1,2 & 3\le i\le6 & i=7\\ \hline
 A\cdot(\ell_j-\epsilon_i) & 0 & s-2 & 4-s
\end{array}
\]
so all these values are nonnegative, and some of them vanish.

Lemma~\ref{lem:non-exposed} settles the case $r=7$, and
Lemma~\ref{lem:more-points} the case $r>7$. For $1\le r\le6$ the cone of
curves is generated by the exceptional classes and the strict transforms
of ruling fibres \cite[Theorem~3.7]{BU26}, and for $r=0$ the nef cone is
spanned by the $H_j$.
\end{proof}

\section{Cones of codimension-two cycles}\label{sec:codimension-two}

In this section we prove Theorem~\ref{thm:codimension-two}, extending the
threefold results of Section~\ref{sec:nine-points} to cycles of
codimension two in every dimension $n\ge3$. In both cases we raise the
dimension by one with an operation that preserves the relevant cones of
cycles. For projective spaces we take cones over subvarieties from an
additional point, which raises the number of points by one. For products
of projective lines we take products with $\PP^1$, which leaves it
unchanged. This explains the different shapes of the two thresholds in
Theorem~\ref{thm:codimension-two}: $n+6=9+(n-3)$ for $\PP^n$, and $7$ in
every dimension for $(\PP^1)^n$.

\subsection{Projective spaces: conification}\label{subsec:conification}

Let $p_0,p_1,\ldots,p_r$ be very general points of $\PP^{m+1}$. Projection
from $p_0$ maps $p_1,\ldots,p_r$ to very general points $q_1,\ldots,q_r$
of a hyperplane $\PP^m$. The cone with vertex $p_0$ over a $k$-dimensional
subvariety $W\subset\PP^m$ of degree $d$ is a $(k+1)$-dimensional
subvariety of the same degree, with multiplicity $d$ at $p_0$ and
multiplicity $\mult_{q_i}W$ at $p_i$, since $p_i$ lies on the line
through $p_0$ and $q_i$. The picture shows a curve $W$ through $q_1$ and
its cone, which passes through $p_1$.

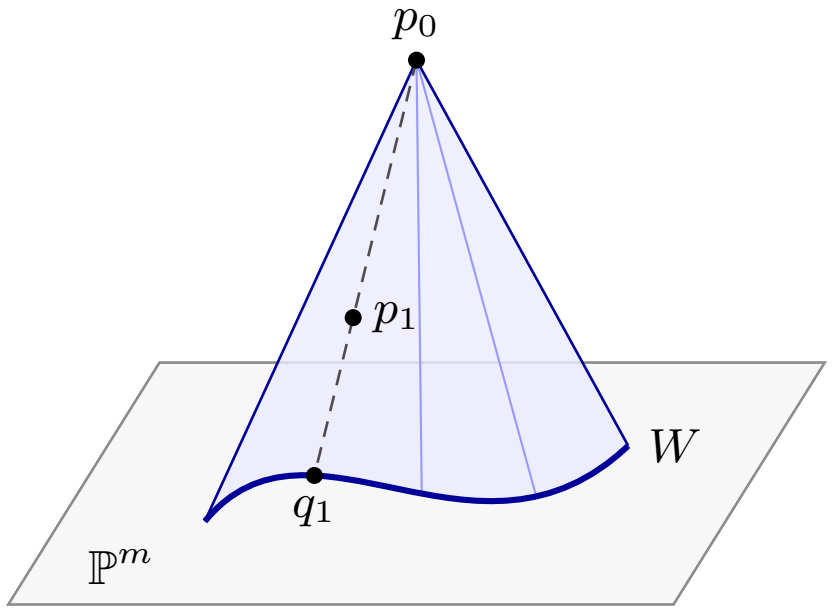
\begin{center}
\begin{tikzpicture}[font=\footnotesize,x=1cm,y=1cm]
  \coordinate (A) at (1.3,.55);
  \coordinate (B) at (4.1,1.05);
  \coordinate (P) at (2.7,3.6);
  \path (A) .. controls (2,1.4) and (3.1,.1) .. (B)
    coordinate[pos=.3] (q1) coordinate[pos=.55] (c2)
    coordinate[pos=.8] (c3);
  \path (q1) -- (P) coordinate[pos=.38] (p1);
  \draw[black!45,line width=.5pt,fill=black!3]
    (0,0)--(4.4,0)--(5.4,1.6)--(1,1.6)--cycle;
  \fill[blue!8,opacity=.8]
    (P)--(A) .. controls (2,1.4) and (3.1,.1) .. (B)--cycle;
  \draw[blue!60!black,line width=.5pt] (P)--(A) (P)--(B);
  \draw[blue!40,line width=.4pt] (P)--(c2) (P)--(c3);
  \draw[black!70,densely dashed,line width=.5pt] (P)--(q1);
  \draw[blue!60!black,line width=1.15pt]
    (A) .. controls (2,1.4) and (3.1,.1) .. (B);
  \fill (P) circle (1.6pt);
  \fill (q1) circle (1.6pt);
  \fill (p1) circle (1.6pt);
  \node[above] at (P) {$p_0$};
  \node[below] at (q1) {$q_1$};
  \node[right] at (p1) {$p_1$};
  \node[right] at (B) {$W$};
  \node at (.75,.25) {$\PP^m$};
\end{tikzpicture}
\end{center}

\begin{proposition}\label{prop:codimension-two}
For $n\ge3$ and $r\ge n+6$, the cone
$\Eff_{n-2}(X_r^n)$ of pseudoeffective cycles of
dimension $n-2$ is not polyhedral.
\end{proposition}

\begin{proof}
Let $h_k$ be the class of a general $k$-plane and $\epsilon_{i,k}$ that of a
$k$-plane in $E_i$. Taking cones with vertex $p_0$, as above, induces the
injective linear map
\begin{equation}\label{eq:conification}
 dh_k-\sum_{i=1}^rm_i\epsilon_{i,k}\longmapsto
 dh_{k+1}-d\epsilon_{0,k+1}-\sum_{i=1}^rm_i\epsilon_{i,k+1}
\end{equation}
from $N_k(X_r^m)_\R$ to $N_{k+1}(X_{r+1}^{m+1})_\R$, where $\epsilon_{0,k+1}$
refers to the exceptional divisor over $p_0$. By
\cite[Lemma~5.6]{CLO16}, this map sends extremal rays of the
pseudoeffective cone to extremal rays, limit classes included. A closed
pointed cone is polyhedral if and only if it has finitely many extremal
rays, so $\NE(X_9^3)$, which is not polyhedral by
Proposition~\ref{prop:nine-points}, has infinitely many of them. Iterating \eqref{eq:conification}
$n-3$ times gives infinitely many extremal rays of
$\Eff_{n-2}(X_{n+6}^n)$, which is therefore not
polyhedral. The case $r>n+6$ follows from Lemma~\ref{lem:more-points}.
\end{proof}

For $n\ge4$ the threshold of Proposition~\ref{prop:codimension-two} is
specific to cycles of codimension two, and does not apply to curves.

\begin{remark}\label{rem:higher-dimensional-mori}
Since $n+6\le2^n$ for $n\ge4$, the cone $\NE(X_{n+6}^n)$ is polyhedral,
generated by exceptional and secant lines \cite[Proposition~4.1]{CLO16},
although Theorem~\ref{thm:main} shows that it becomes non-polyhedral for
sufficiently large $r$. For instance, $X_{10}^4$ has polyhedral cone of
curves but non-polyhedral cone of surfaces. In fact, combining
\cite{CLO16} with Theorem~\ref{thm:codimension-two}, the cone of surfaces
of $X_r^4$ is polyhedral for $r\le8$ and not polyhedral for $r\ge10$, so
only the case $r=9$ remains open.
\end{remark}

\subsection{Products of projective lines: products with $\PP^1$}
\label{subsec:products}

For $(\PP^1)^n$ we raise the dimension by taking products with $\PP^1$,
which does not change the number of points. Write
$(\PP^1)^{m+1}=(\PP^1)^m\times\PP^1$, let $p_1,\ldots,p_r$ be very
general points of $(\PP^1)^{m+1}$, and let $q_1,\ldots,q_r$ be their
projections to $(\PP^1)^m$. If a subvariety $W\subset(\PP^1)^m$ passes
through $q_\nu$ with multiplicity $\mu$, then $W\times\PP^1$ passes
through $p_\nu$ with the same multiplicity. This embeds the cone of
codimension-two cycles of the blow-up of $(\PP^1)^m$ into that of
$(\PP^1)^{m+1}$, and the image is the face on which the coefficients
involving the last factor vanish. Conversely, a cycle in this face is
recovered by intersecting it with a general fibre
$F_t=(\PP^1)^m\times\{t\}$. The delicate point is that a cycle with large
multiplicity at $p_\nu$ must contain the whole line
$L_\nu=\{q_\nu\}\times\PP^1$, and this is where \cite[Lemma~3.8]{BU26}
enters.

The picture shows both operations schematically, with $(\PP^1)^m$ drawn
horizontally and the last factor vertically. On the left, a cycle $W$
through $q_1$ gives $W\times\PP^1$, which passes through $p_1\in L_1$. On
the right, a cycle $Z_0$ containing $L_1$ meets the fibre $F_t$ in a cycle
$W$ through $q_1$, or more precisely through the point $(q_1,t)$ of
$F_t\cong(\PP^1)^m$.

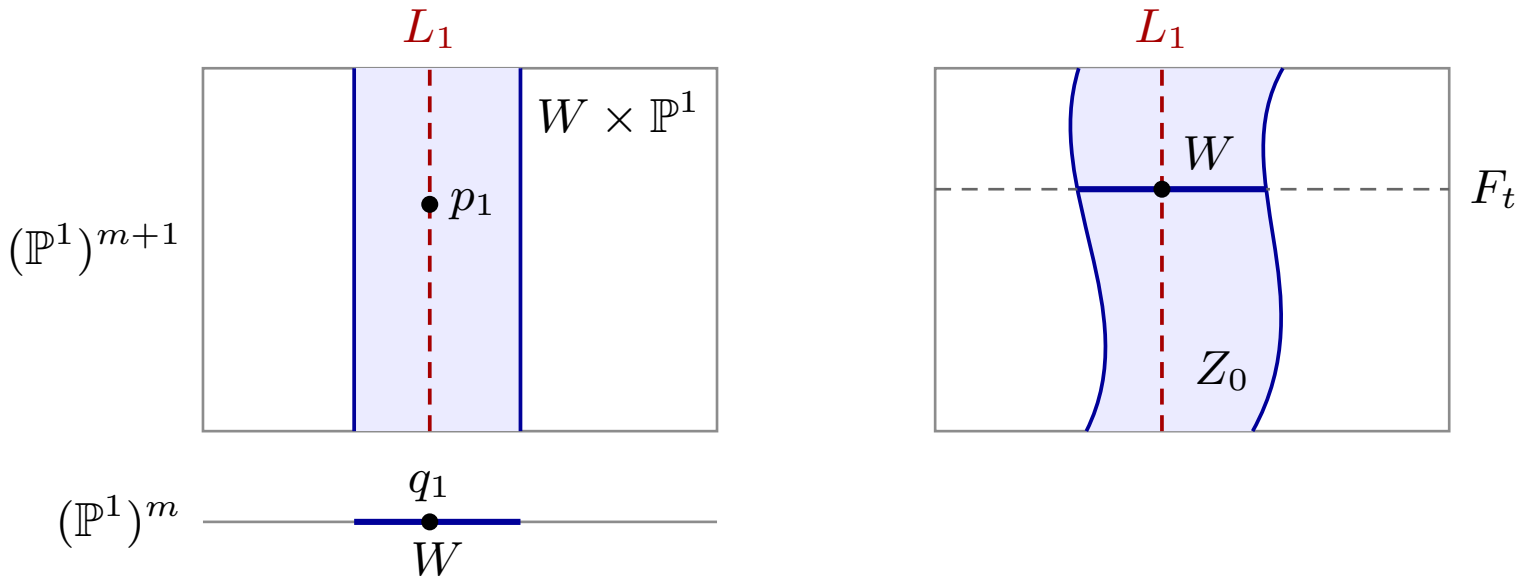
\begin{center}
\begin{tikzpicture}[font=\footnotesize,x=1cm,y=1cm,baseline=0pt]
  \draw[black!45,line width=.5pt] (0,0) rectangle (3.4,2.4);
  \fill[blue!8] (1,0) rectangle (2.1,2.4);
  \draw[blue!60!black,line width=.7pt] (1,0)--(1,2.4) (2.1,0)--(2.1,2.4);
  \draw[red!65!black,densely dashed,line width=.7pt] (1.5,0)--(1.5,2.4);
  \fill (1.5,1.5) circle (1.6pt);
  \node[right] at (1.5,1.5) {$p_1$};
  \node[red!65!black,above] at (1.5,2.4) {$L_1$};
  \node at (2.75,2.1) {$W\times\PP^1$};
  \draw[black!45,line width=.5pt] (0,-.6)--(3.4,-.6);
  \draw[blue!60!black,line width=1.15pt] (1,-.6)--(2.1,-.6);
  \fill (1.5,-.6) circle (1.6pt);
  \node[above] at (1.5,-.6) {$q_1$};
  \node[below] at (1.55,-.6) {$W$};
  \node[left] at (0,1.2) {$(\PP^1)^{m+1}$};
  \node[left] at (0,-.6) {$(\PP^1)^m$};
\end{tikzpicture}
\hspace{3em}
\begin{tikzpicture}[font=\footnotesize,x=1cm,y=1cm,baseline=0pt]
  \draw[black!45,line width=.5pt] (0,0) rectangle (3.4,2.4);
  \def\band{(1,0) .. controls (1.4,.8) and (.7,1.6) .. (.95,2.4)
    -- (2.3,2.4) .. controls (1.9,1.7) and (2.6,.9) .. (2.1,0) -- cycle}
  \fill[blue!8] \band;
  \draw[blue!60!black,line width=.7pt]
    (1,0) .. controls (1.4,.8) and (.7,1.6) .. (.95,2.4)
    (2.1,0) .. controls (2.6,.9) and (1.9,1.7) .. (2.3,2.4);
  \draw[red!65!black,densely dashed,line width=.7pt] (1.5,0)--(1.5,2.4);
  \draw[black!60,densely dashed,line width=.5pt] (0,1.6)--(3.4,1.6);
  \begin{scope}
    \clip \band;
    \draw[blue!60!black,line width=1.15pt] (0,1.6)--(3.4,1.6);
  \end{scope}
  \fill (1.5,1.6) circle (1.6pt);
  \node[red!65!black,above] at (1.5,2.4) {$L_1$};
  \node[right] at (3.4,1.6) {$F_t$};
  \node[above right] at (1.5,1.6) {$W$};
  \node at (1.9,.4) {$Z_0$};
\end{tikzpicture}
\end{center}

\begin{proposition}\label{prop:product-codimension-two}
For $n\ge3$ and $r\ge7$, the cone
$\Eff_{n-2}(Y_r^n)$ is not polyhedral.
\end{proposition}

\begin{proof}
We show that taking products with $\PP^1$ identifies the codimension-two
pseudoeffective cone in dimension $m$ with an exposed face of the one in
dimension $m+1$, for the same number of points. Since a face of a
polyhedral cone is polyhedral, the statement then follows from
Proposition~\ref{prop:seven-product-points} by induction on $n$.

Fix $m\ge3$, very general points
$p_1,\ldots,p_r\in(\PP^1)^{m+1}$, and their projections
$q_1,\ldots,q_r\in(\PP^1)^m$, which are distinct and very general. Let
$Y$ and $Y^+$ be the blow-ups of $(\PP^1)^m$ at the $q_\nu$ and of
$(\PP^1)^{m+1}$ at the $p_\nu$, so that $Y\cong Y_r^m$ and
$Y^+\cong Y_r^{m+1}$. For $1\le i<j\le m+1$, let $h_{ij}^+$ be the class
of the inverse image in $Y^+$ of a general fibre of the projection of
$(\PP^1)^{m+1}$ to the factors $i$ and $j$, and let $\epsilon_\nu^+$ be the
class of an $(m-1)$-plane in the exceptional divisor over $p_\nu$. Define
$h_{ij}$, for $i<j\le m$, and $\epsilon_\nu$ on $Y$ in the same way. These
classes form bases of $N_{m-1}(Y^+)_\R$ and $N_{m-2}(Y)_\R$.

We claim that the injective linear map
\[
 c\colon N_{m-2}(Y)_\R\to N_{m-1}(Y^+)_\R,\qquad
 h_{ij}\mapsto h_{ij}^+,\quad \epsilon_\nu\mapsto \epsilon_\nu^+,
\]
preserves effectivity. This is clear for exceptional cycles. For a
non-exceptional integral cycle $Z\subset Y$, let $W\subset(\PP^1)^m$ be
its image, and let $Z'\subset Y^+$ be the strict transform of
$W\times\PP^1$. Since
$\mult_{p_\nu}(W\times\PP^1)=\mult_{q_\nu}W$ for every $\nu$, we have
$[Z']=c([Z])$.

For $\alpha=\sum_{i<j}a_{ij}h_{ij}^+-\sum_\nu b_\nu \epsilon_\nu^+$ in
$N_{m-1}(Y^+)_\R$, put $\delta(\alpha)=\sum_{i\le m}a_{i,m+1}$. This is
nonnegative on $\Eff_{m-1}(Y^+)$, as all the
coefficients $a_{ij}$ are, so $\ker\delta$ cuts out an exposed face. We
claim that
\begin{equation}\label{eq:product-cycle-face}
 c\bigl(\Eff_{m-2}(Y)\bigr)
 =\Eff_{m-1}(Y^+)\cap\ker\delta .
\end{equation}
The inclusion $\subseteq$ is clear. For the converse, define
\[
 c'(\alpha)=\sum_{1\le i<j\le m}a_{ij}h_{ij}
 -\sum_\nu\bigl(b_\nu-\delta(\alpha)\bigr)\epsilon_\nu ,
\]
so that $c'\circ c=\mathrm{id}$. If $\alpha$ is pseudoeffective and
$\delta(\alpha)=0$, then $a_{i,m+1}=0$ for every $i$, since these
coefficients are nonnegative with sum zero; hence $\alpha=c(c'(\alpha))$.
It therefore suffices to show that $c'$ preserves effectivity.

Since $c'(\epsilon_\nu^+)=\epsilon_\nu$, let
$\alpha=[Z]$ with $Z\subset Y^+$ integral and not exceptional, and let
$Z_0\subset(\PP^1)^{m+1}$ be its image. Put
\[
 L_\nu=\{q_\nu\}\times\PP^1,\qquad
 F_t=(\PP^1)^m\times\{t\},
\]
so that $L_\nu$ is the fibre through $p_\nu$ of the projection onto the
first $m$ factors, and $F_t$ is a fibre of the projection onto the last
one. By \cite[Lemma~3.8]{BU26}, applied to the blow-up at $p_\nu$ only,
if $b_\nu>\delta(\alpha)$ then $Z_0$ contains $L_\nu$ with multiplicity
at least $b_\nu-\delta(\alpha)$. For general $t\in\PP^1$, the
intersection of $Z_0$ with $F_t\cong(\PP^1)^m$ is an effective cycle $W$,
possibly zero, with multiplicities
$\mu_\nu=\mult_{q_\nu}W\ge\max\{0,b_\nu-\delta(\alpha)\}$, whose strict
transform $\widetilde W\subset Y$ has class
$\sum_{i<j\le m}a_{ij}h_{ij}-\sum_\nu\mu_\nu \epsilon_\nu$. (If $Z_0$ lies in a
fibre of the projection onto the last factor, then $W=0$ and $Z_0$
contains no $L_\nu$, so $b_\nu\le\delta(\alpha)$.) Hence
\[
 c'(\alpha)=[\widetilde W]
 +\sum_\nu\bigl(\mu_\nu-b_\nu+\delta(\alpha)\bigr)\epsilon_\nu
\]
is effective. This proves \eqref{eq:product-cycle-face}, whose
right-hand side is an exposed face of
$\Eff_{m-1}(Y^+)$.
\end{proof}

\end{document}